%% file: ScalingLimit.tex
\documentclass[11pt]{article}        	
\usepackage{amsfonts, amssymb,hyperref}	
\usepackage{amsmath,bm}%
\usepackage{graphicx}
\usepackage{comment}
\usepackage{amsthm}
\RequirePackage{subcaption}
\theoremstyle{plain}
\newtheorem{theorem}{Theorem}[section]
\newtheorem{lemma}[theorem]{Lemma}
\newtheorem{proposition}[theorem]{Proposition}

\theoremstyle{definition}
\newtheorem{definition}[theorem]{Definition}
\newtheorem{assumption}{Assumption}

\newtheorem{remark}[theorem]{Remark}

\title{A mean-field model of default contagion:\\ common jumps from independent shocks}
\author{Rama Cont and Archi De\\
\ \\
Mathematical Institute, University of Oxford}
\date{2026}
\newcommand{\eqn}[0]{\begin{array}{rcl}}
\newcommand{\eqnend}[0]{\end{array} }  	

\begin{document}
\maketitle

\begin{abstract}
We study a particle system with mean-field interactions and heavy tailed noise, representing a model of firm growth with default contagion.  
Dynamics are driven by common and independent shocks, the latter having a finite fourth moment and regularly varying lower tail.
Firms default when their value reaches zero; each default induces a multiplicative loss on all surviving firms.
 In the limit of large  number of firms and small time step, we  show that the behaviour of the system is governed by a single rare-event rate. If this rate vanishes, defaults disappear in the limit; if it diverges, systemic collapse occurs. In the critical regime, the joint empirical distribution of firm values and exposures converges to the solution of a mean-field stochastic partial differential equation, driven by a Brownian motion and a simple counting process. The jumps, common to all firms, arise from extreme values of the independent shocks; their intensity is an explicit functional of the distribution of firm values. We prove uniqueness in law for the limit equation, give a conditional McKean–Vlasov representation, and present examples with self-exciting defaults and with a stationary regime.
\end{abstract}
\newpage
\tableofcontents
\newpage

\input{Section1}
\input{Model}
\input{Section5}
\input{Examples}

\appendix

\input{ScalingLimit.bbl}

\section{Technical proofs}

\input{AppendixA}
\section{Tightness for Scaling Limit}
\input{AppendixB}
\section{Identification of the limit}\label{appendix.C}
\input{AppendixC}

\end{document}

%% file: Section1.tex
\section{Introduction}
In many large systems with interacting components, idiosyncratic fluctuations are typically averaged out at the aggregate level, leading to a deterministic evolution in the absence of common noise. Yet interactions between agents may amplify micro-level fluctuations and generate aggregate shocks that persist in  large populations. An important example is default contagion in financial systems, where the failure of a single institution may result in a aggregate losses across  the system. This raises a natural question: under what conditions can  large idiosyncratic  shocks generate aggregate-level discontinuities in the dynamics of a large population, without an exogenous source of common jump risk?

We investigate this question in a stochastic model of firm growth with mean-field interactions through default contagion.  We study how  idiosyncratic tail events generate aggregate jump risk in a
large population of firms linked by default contagion. Firm values evolve
in discrete time under common and idiosyncratic shocks, with growth rates
and volatilities that may depend on the empirical distribution of firm
values. Firms default when their updated value becomes non-positive and
are immediately replaced, maintaining a constant population size.
Defaults induce proportional losses across the population at the
following update. The exposure of firm $i$ to the number of defaults is described by a  random 
function $f_i$. The single-default exposures $\alpha_i=f_i(1)$ are
independent and identically distributed with law $G$, satisfy
$0<\alpha_i\le 1-\epsilon$ for some $\epsilon>0$, and remain attached to
their firm labels after replacement.
The idiosyncratic shocks have finite fourth moments and a
regularly varying lower tail with exponent $a>4$. 

We consider
a scaling limit in which the number of firms $N$ increases and
the time step $\Delta_N$ decreases. The asymptotic behaviour
of the system is governed by the aggregate rare-event rate
\[
 \kappa_N
 :=\frac{N}{\Delta_N}
   \mathbb P(\epsilon_k^{i,N}\leq-\Delta_N^{-1/2}).
\]
In Theorem~\ref{thm.scalingdefaultrisk} we identify three scaling regimes: \begin{itemize}
    \item No defaults: If $\kappa_N\to0$,
defaults vanish asymptotically on fixed time horizons and the distribution of firm values is the solution of a stochastic PDE driven by Brownian motion.
\item Systemic collapse: If $\kappa_N\to\infty$, the number of defaults diverges
in probability,   the empirical distribution $\mu_t^N$ of firm values
  concentrates at zero. 
\item Critical regime:
when  $\kappa_N\to\kappa\in(0,\infty)$, the joint empirical distribution $\Gamma_t^N$ of firm values and exposures converges to the solution of a stochastic PDE driven by a Brownian motion and a counting process  with stochastic intensity, corresponding to defaults.
For a Pareto  lower tail \(\mathbb P(\epsilon\le-z)\sim A\ z^{-a}\), this corresponds to \(\Delta_N\sim c_0N^{-2/(a-2)}\), giving \(\kappa=Ac_0^{(a-2)/2}\).  
\end{itemize}
In the critical regime, the limiting state is the joint distribution
$\Gamma_t$ of firm values and    exposures, whose first marginal is the distribution $\mu_t$  of firm values. This joint distribution solves a measure-valued
stochastic evolution equation driven by common Brownian noise and a
simple counting process $J$. The  default intensity is
\[
 \lambda_t=\kappa\int
 \sigma_1(x,\mu_{t-})^a\,\mu_{t-}(dx),
 \qquad \kappa=\lim_{N\to\infty}\kappa_N,
\]
where $\sigma_1$ is the idiosyncratic volatility. 
At a jump time of $J$, the joint distribution is updated as
\[
    \Gamma_t=\mathcal T_\#\Gamma_{t-},
    \qquad
    \mathcal T(x,u)=((1-u)x,u).
\]
Although each firm carries weight \(1/N\) in the empirical distribution,
a single default triggers proportional losses across the population whose
magnitudes do not vanish as \(N\) increases. Under critical scaling, the
aggregate rate of defaults remains finite. Ordinary fluctuations of the
idiosyncratic shocks produce the diffusive dynamics, while their extremes
survive through the default counting process: aggregate jumps arise
although the shocks have finite fourth moments and there is no exogenous
common jump. After a default, firm values and exposures generally become
dependent, so the distribution $\mu_t$ of firm values alone does not
determine the next jump.

The convergence argument in the proof of Theorem~\ref{thm.scalingdefaultrisk} combines tightness with identification of
the limit. Under additional assumptions on the effective drift and
diffusion coefficients, Theorem \ref{thm:uniqueness-36} establishes uniqueness in law in the class of
weak measure-valued solutions, yielding convergence of the full sequence
in the critical and vanishing-default regimes.
Regular variation of the lower tail plays a crucial role:
it ensures that contagion does not alter the asymptotic
order of default probabilities, in contrast to the case
of Gaussian shocks (Remark~\ref{rem:regular-variation}).

We also provide a conditional McKean--Vlasov representation of the
limit (Proposition \ref{prop:cmv-representation}). When the growth rate and the idiosyncratic volatility are bounded
and Lipschitz in the firm value and in the distribution of firm values,
with the volatility bounded away from zero, every weak solution whose
initial joint distribution is deterministic and belongs to the
Wasserstein space \(\mathcal P_3(E)\) is
the conditional law, given the common noise, of a representative firm
carrying a fixed exposure mark. The limiting equation is generally
nonlinear, since both the firm dynamics and the default intensity may
depend on that distribution. 

Explicit solutions  are
available in selected cases. 
The examples in Section~\ref{sec.examples} illustrate
self-exciting defaults, an exact separation of the
population mean and relative firm values in a nonlinear
growth model, and the existence of a stationary regime
with heterogeneous default exposures.
\subsection{Relation to previous work}

\paragraph{Emergence of common noise in mean-field systems}
Simultaneous jumps in interacting particle systems are studied
by Andreis, Dai Pra and Fischer \cite{ADPF18}, who establish
well-posedness of the McKean--Vlasov limit and propagation
of chaos. In their scaling, collateral jumps of size $1/N$
contribute an averaged drift in the limit.
Erny, L\"ocherbach and Loukianova
\cite{ErnyLocherbachLoukianova2021,ErnyLocherbachLoukianova2022}
show how centered simultaneous jumps at the microscopic level
generate common Brownian noise or common martingale measures
in the mean-field limit, leading to conditional propagation
of chaos.
L\"ocherbach, Loukianova and Marini
\cite{locherbach2025,locherbach2025weak}
obtain common stable noise by aggregating scaled heavy-tailed
collateral jumps.
Conditional McKean--Vlasov equations driven by common
Poissonian noise, with distribution-dependent intensity
kernels, are studied by Hern\'andez-Hern\'andez and
Ricalde-Guerrero \cite{HernandezRicalde2025}, who establish
conditional propagation of chaos for particle systems
with common noise.

In contrast, in our model the common counting process is not
specified at the microscopic level but emerges from extreme values of
idiosyncratic shocks under a critical joint scaling of
population size and interaction frequency.
Ordinary idiosyncratic fluctuations generate diffusive dynamics,
while rare threshold exceedances induce common jumps of
nonvanishing magnitude. Unlike models in which common stable
noise arises through the aggregation of infinite-variance shocks, this mechanism operates with input noise having
{\it finite} fourth moments. The intensity of the resulting
finite-activity counting process is determined
by the tail behavior of the microscopic noise and the distribution of particle states.
Faggionato, Jara and Landim \cite{Faggionato09} provide a further example in
which microscopic heavy-tailed randomness can survive at the
macroscopic scale, through random hydrodynamic limits for exclusion
processes with heavy-tailed inverse conductances. In our setting, the
heavy tail enters through threshold exceedances, while the contagion
interaction determines their aggregate impact.

\paragraph{Contagion through threshold crossings}
The interaction mechanism in our model is close to that of
Delarue, Inglis, Rubenthaler and Tanr\'e
\cite{DelarueInglisRubenthalerTanre2015a,DelarueInglisRubenthalerTanre2015b},
where interactions are mediated through counts of threshold crossings.
The scaling and limiting dynamics are different: their interactions
involve population-normalized firing counts, whereas our critical scaling
retains an unnormalized aggregate default point process, with each event
producing a nonvanishing multiplicative loss. Its stochastic intensity
arises from extreme idiosyncratic shocks rather than a
diffusion-generated boundary flux.
The model of \cite{DelarueInglisRubenthalerTanre2015b} inspired a range of
models of default contagion based on absorbed diffusions interacting
through threshold hitting times \cite{HamblyLedger2017}, with common
noise and endogenous contagion
\cite{HamblySojmark2019,HamblyLedgerSojmark2019,NadtochiyShkolnikov2019,LedgerSojmark2021,Hambly2025},
which can generate macroscopic default cascades and discontinuities in
the limiting loss process. In the present model, aggregate jumps are
triggered by tail events of independent noise terms, with a proportional
contagion loss whose size is fixed for each firm and may differ across
firms.
In particular, whereas discontinuities in the loss process of   threshold models correspond to a non-zero fraction of firms defaulting over a vanishing time interval, our model generates systemic jumps from isolated defaults. This distinction is economically relevant: substantial losses across financial institutions need not be accompanied by mass defaults.
\paragraph{Default clustering and credit contagion}
Our model provides a bridge between structural models of default risk, where default events are modeled as level crossing times \cite{BlackCox1976,Merton1974}  and intensity-based models, which specify
default intensities exogenously \cite{DuffieSingletonBook}.
 In our setting, defaults are modeled at the firm level as threshold-crossing events, while the aggregate default intensity emerges endogenously in the scaling limit from the tail behavior of firm-level shocks. Our analysis thus provides a link between bottom-up and top-down models of portfolio credit risk \cite{Giesecke2008}.

The construction in Section \ref{sec.examples} provides a
micro-foundation for self-exciting models of
aggregate defaults, which have been the focus
of many studies in the credit risk literature \cite{EGG10,CMZ12}.  
 The self-exciting feature arises
when contagion affects the distribution of firm values in a way that
increases volatility of shocks.

Empirical evidence motivates accounting for unobserved heterogeneity
and dependence in default risk. Das, Duffie, Kapadia and Saita
\cite{DasDuffieKapadiaSaita2007} find default clustering beyond that
explained by their fitted observable-factor model, rejecting the joint
hypothesis of correctly specified intensities and doubly stochastic
defaults. Duffie, Eckner, Horel and Saita
\cite{DuffieEcknerHorelSaita2009} model residual dependence through a
common latent frailty process, together with firm-specific latent
heterogeneity. The heterogeneous exposures $\alpha_i$ represent persistent
differences in susceptibility to contagion. When unobserved, they are
analogous to latent firm characteristics, acting through contagion
losses and the subsequent firm-value dynamics. This mechanism complements
frailty-based explanations of clustering: defaults reduce
surviving firms' values and can thereby increase subsequent default
intensities.

Earlier models of credit contagion include those of Giesecke and Weber
\cite{GW04,GW06}, based on local interactions on a lattice, a geometry
which is difficult to justify for economic linkages, and the mean-field
models of Dai Pra, Runggaldier, Sartori and Tolotti \cite{DPRST09} and
Dai Pra and Tolotti \cite{DPT09}, who establish large-population limits,
large deviations and fluctuation results for empirical quantities and
portfolio losses in intensity-based models of financial distress, the
latter with heterogeneous firm characteristics.
Giesecke, Spiliopoulos, Sowers and Sirignano \cite{GSSS15} derive a
measure-valued large-portfolio limit whose density satisfies a nonlinear
SPDE.

\paragraph{SPDEs with jumps and conditional McKean-Vlasov representation}
The limiting behavior of the system is described in terms of a mean-field
stochastic PDE with jumps. Properties of such equations have been studied
by Dumitrescu, \O{}ksendal and Sulem \cite{dumitrescu2018stochastic}.
In the absence of jumps, the limit is a stochastic nonlinear
Fokker--Planck equation with common noise; such equations have been
studied by Coghi and Gess \cite{coghi2019stochastic}.
The tightness and identification strategy follows the general
scaling limit methodology for interacting particle systems
\cite{Landim}.
The conditional-law description in Section \ref{sec.uniqueness} uses
techniques developed in the study of mean-field systems with common noise
\cite{CarmonaDelarueLacker2016} and the superposition theorem of Lacker,
Shkolnikov and Zhang \cite{LackerShkolnikovZhang2023}. We prove uniqueness through coupling estimates for
representative processes. A compatible Poisson representation and Kurtz's
weak and strong solution theory \cite{Kurtz2014} then yield
uniqueness in law in the full class of weak measure-valued solutions.

\subsection{Outline}

Section \ref{sec.model} describes the model and the scaling regime we are interested in. Section~\ref{sec.scalinglimit} states the
assumptions, classifies the scaling regimes and identifies the limiting
equation. Section~\ref{sec.scalingproof} gives the proof of Theorem~\ref{thm.scalingdefaultrisk}, with technical estimates and
limit-identification arguments in Appendices~A--C. Section~\ref{sec.uniqueness} establishes
uniqueness and the conditional McKean--Vlasov representation, completing
the full-sequence convergence argument. 
Section ~\ref{sec.examples} presents examples with stochastic default intensity, self-exciting defaults, nonlinear firm growth, and a stationary regime.

%% file: Model.tex
\section{A stochastic growth model with mean-field interaction and heavy-tailed noise}
\label{sec.model}

Consider  $N$ firms labeled $i=1,\ldots,N$ evolving over a time grid $t_k=k\Delta_N, k=0,1,..$. The net value (equity) of each firm $i$  is represented by  a positive process $(X^{i,N}_k, k\in \mathbb{N}).$
The system progresses through the time steps $k=0,1,\ldots,$ as follows.
\begin{align}
    R^{i,N}_k:= 1+ b\left(X^{i,N}_k,\mu^{N}_{k\Delta_N}\right)\Delta_N+\sigma_0\ \sqrt{\Delta_N}\ \epsilon^{0,N}_k+\sigma_1\left(X^{i,N}_k,\mu^{N}_{k\Delta_N}\right) \sqrt{\Delta_N}\ \epsilon^{i,N}_{k}-f_i\left(D^N_k\right)\nonumber
\end{align}
and
    \begin{align}
        X^{i,N}_{k+1}= \begin{cases}
      \ X^{i,N}_{k}R^{i,N}_k,&  \  X^{i,N}_{k}R^{i,N}_k>0 \\
    \ \eta^{i,N}_{k+1},& \ \text{otherwise}
     \end{cases}
\label{eq.scalingdefaultNsystem}
    \end{align}
where
\begin{itemize}
\item 
$ \mu^{N}_{t}:=\dfrac{1}{N}\sum_{i=1}^N\delta_{X^{i,N}_{k}} $ for $ k\Delta_N\leq t< (k+1)\Delta_N$ denotes the empirical distribution at $t$;
\item $b\left(x, \mu \right)$ represents the growth rate of the firm, which can depend on the firm's net worth $x$ and the distribution $\mu$ of firm values; in accordance with empirical observations on firm growth \cite{fernholz1982,fernholz2002} we will consider examples where $x\mapsto b(x,\mu)$ is non-increasing in Sec. \ref{sec.examples}. 

\item $ D^N_k=\sum_{i=1}^N 1_{\{X^{i,N}_{k-1}R^{i,N}_{k-1}\leq 0\}}=\sum_{i=1}^N1_{\{R^{i,N}_{k-1}\leq 0\}}$ represents the number of defaults ( firm replacements ) at the time step $k\geq 1$ with $D^N_0\equiv 0$.
\item  $f_i:\mathbb{N}\cup \{0\}\to [0,\infty)$ represents the {\it exposure} of the return of  firm $i$  to defaults of other firms in the system. We will allow this quantity to be heterogeneous by modeling $f_i$ as independent random functions (see Assumption \ref{as.scalingdefaultfgrowth} below).
\item $(\epsilon^{i,N}_k, i=1,\ldots,N,\ N\geq 1,\  k\geq 1)$ is a family of independent identically distributed (IID) random variables representing the idiosyncratic component of the return of the $i$th firm in the absence of exits.
\item $(\epsilon^{0,N}_k, N\geq 1,\  k\geq 1)$ is an IID family of random variables representing the common component of return for all firms in the system.
\item $\sigma_0\geq 0$ represents the   volatility (standard deviation) of common shocks;
\item  $\sigma_1: \mathbb{R}\times \mathcal{P}_3(\mathbb{R})\mapsto [0,\infty)$ represents the volatility of idiosyncratic (firm-specific) shocks, which is a function of the firm's net worth and the present firm value distribution;
\item When a firm defaults, it is replaced by another firm with state $\eta^{i,N}_{k}$, where $(\eta^{i,N}_k, i=1,\ldots,N,\ N\geq 1, \ k\geq 1)$ is an IID family. 
\end{itemize}
The first equation in \eqref{eq.scalingdefaultNsystem} may be rewritten as \begin{equation}
R_k^{i,N}-1
=
b(X_k^{i,N},\mu_{k\Delta_N}^{N})\Delta_N
+\sigma\sqrt{\Delta_N}
 \left(\rho_k\,\epsilon_k^{0,N}
       +\sqrt{1-\rho_k^2}\,\epsilon_k^{i,N}\right)
-f_i(D_k^N)
    \end{equation}
    where $\sigma=\sqrt{\sigma_0^2+\sigma_1^2}$ now represents the volatility of the returns, and \begin{equation}
       \label{eq.correlation} 
\rho_k=\rho_k^{i,N}
=
\frac{\sigma_0}
{\sqrt{\sigma_0^2+
 \sigma_1^2(X_k^{i,N},\mu_{k\Delta_N}^{N})}}
 \in [0,1]
    \end{equation} represents the correlation between the growth rate of firm $i$ and the common shock, which is in general a function of $X^{i,N}_k$ and the distribution $\mu^{N}_{k\Delta_N}$.

 A version of this multiplicative stochastic growth model with default/exit, but without the interaction terms $f_i$, was studied in \cite{sornette1997}, who showed that it leads to stationary distributions with heavy (Pareto) tails for firm size.
\section{Scaling limit}
\label{sec.scalinglimit}
We study the behavior of the empirical distribution process $\mu^N$ as
$N\to\infty$ and $\Delta_N\to0$. The three regimes in
Figure~\ref{fig.scalingdefaultscale} are determined by the aggregate
rare-event rate $\kappa_N$ defined in~\eqref{as.scalingdefaultscale}.
\begin{figure}[h]
    \centering
    \begin{tabular}{@{}ccc@{}}
    \fbox{\parbox[c][2.6cm][c]{.27\linewidth}{\centering
      \textbf{Vanishing defaults}\\[4pt]
      $\kappa_N\to0$\\[6pt]
      $J=0$\\ Continuous SPDE}}
    &
    \fbox{\parbox[c][2.6cm][c]{.27\linewidth}{\centering
      \textbf{Critical regime}\\[4pt]
      $\kappa_N\to\kappa\in(0,\infty)$\\[6pt]
      $J$: counting process\\ SPDE with jumps}}
    &
    \fbox{\parbox[c][2.6cm][c]{.27\linewidth}{\centering
      \textbf{Systemic collapse}\\[4pt]
      $\kappa_N\to+\infty$\\[6pt]
      $J_t^N\to+\infty$ in probability\\ $\mu_t=\delta_0$ ($t>0$)}}
    \end{tabular}
    \caption{Scaling regimes for regularly varying lower tails.}
    \label{fig.scalingdefaultscale}
\end{figure}
\subsection{Notations}
We use the following notations.
\begin{itemize}
    \item $C_b(E)$ : space of bounded continuous functions on the Euclidean space $E$.
    \item $C_c(E)$ : space of  continuous functions with compact support in $E$.
    \item $C^k_b(E)$ : space of  functions in $C_b(E)$ with $k$ bounded continuous derivatives.
    \item $C^k_c(E)$ : space of  functions in $C_c(E)$ with $k$ bounded continuous derivatives.
        \item $D([0,T],M)$ : space of $M$-valued RCLL paths on the time interval $[0,T]$, where $M$ is a topological space, equipped with the Skorokhod topology. 
    \item $\mathcal{L}(X)$: probability distribution of the random variable $X$.
    \item $\mathcal{L}(X|\mathcal{F})$ : the conditional distribution of the random variable $X$ given the $\sigma$-algebra $\mathcal{F}$.
    \item $\mathcal{P}(M)$ : space of  probability measures on the topological space $M$, equipped with the topology of weak convergence.
    \item $\langle \nu,g\rangle:=\int_E g(x)\nu(dx)$ for probability measure $\nu$ on $E$ and function $g$ on $E$.
    \item $\mathcal{P}_p(E)$ the space of probability measures on $E$ with finite $p$-th moment for $p\geq 1$, equipped with the $p$-Wasserstein distance
$$\mathcal{W}_p(\mu,\nu):=\inf_{(X,Y)\sim\Pi(\mu,\nu)}\left(\mathbb{E}|X-Y|^p\right)^{1/p}$$
where $\Pi(\mu,\nu)$ denotes the set of all couplings of $\mu$ and $\nu$.
\end{itemize}

 \subsection{Assumptions}
A sequence of probability distributions $\nu^N$ on $E^N$ is called $\nu$-chaotic for  $\nu\in {\cal P}(E)$ if for any $k\in\mathbb{N}$, and any function $\varphi_k\in C_b(E^k)$,
\begin{align}
    \langle \nu^N, \varphi_k\otimes 1^{\otimes N-k}\rangle \mathop{\longrightarrow}^{N\to\infty}\langle\nu^{\otimes k},\varphi_k\rangle\nonumber
\end{align}
In other words, the joint law of any $k$ coordinates  converges weakly to  $\nu^{\otimes k}$ on $E^k$.

We now state the assumptions on the model.
\begin{assumption}[Common Noise]  $(\epsilon^{0,N}_k,\ N\geq 1,\ k\geq 0)$ are mean-zero IID random variables with a compact support and variance $1$.
\label{as.scalingdefaultcommnoise}
\end{assumption} 
\begin{assumption}[Idiosyncratic shocks]   $(\epsilon^{i,N}_{k},\ i=1,\ldots,N,\ N\geq 1,\ k\geq 0)$ is a family of IID random variables, independent from the common noise $(\epsilon^{0,N}_{k},N\geq 1,\ k\geq 0)$ and satisfying the following moment conditions. 
    \begin{align}
\mathbb{E}\left[\epsilon^{i,N}_{k}\right]= 0,\ \mathbb{E}\left[\left(\epsilon^{i,N}_{k}\right)^2\right]=1,\  \mathbb{E}\left[\left|\epsilon^{i,N}_{k}\right|^4\right]<\infty\nonumber
    \end{align}
\label{as.scalingdefaultmoments}
\end{assumption}
\begin{assumption}[Regular variation of the lower tail]
\label{as.scalingdefaulttail}
There exists $a>4$   such that the  lower tail of the
idiosyncratic noise term satisfies
\begin{equation}
 \overline F_-(z):=\mathbb P(\epsilon_k^{i,N}\le -z)
 \mathop{\sim}^{z\to\infty} \frac{L(z)}{z^a}, 
 \label{eq:tail}
\end{equation}
where $L$ is a positive function slowly varying at infinity: $L(cz)/L(z)\to1$ as $z\to\infty$ for every $c>0$.
\end{assumption}
By the uniform convergence theorem for regularly varying functions
\cite{resnick2007heavy},
\begin{equation}
 \frac{\overline F_-(cz)}{\overline F_-(z)}\longrightarrow c^{-a},
 \qquad z\to\infty,
 \label{eq:tail-uniform}
\end{equation}
uniformly for $c$ in compact subsets of $(0,\infty)$.
In particular, the pure-power tail is the special case
$L(z)\to c_{\rm tail}\in(0,\infty)$.

\begin{assumption}[Heterogeneous exposure to defaults]
\label{as.scalingdefaultfgrowth}
The random functions $(f_i)_{i\geq 1}$ are independent and identically
distributed, independent of the initial values, replacement
values and all driving shocks.  There exists
$\epsilon\in(0,1)$ such that, almost surely,
\[
 f_i(0)=0,
 \qquad
 0<\alpha_i:=f_i(1)\le f_i(d)\le1-\epsilon,
 \qquad d\ge1.
\]
We denote
$G:=\mathcal L(\alpha_i)$ the law of $\alpha_i=f_i(1)$.
\end{assumption}

\begin{assumption}[Regularity of coefficients] The following functions are jointly Lipschitz continuous $$b: \mathbb{R}\times\mathcal{P}_3(\mathbb{R})\mapsto \mathbb{R}, \quad \sigma_1: \mathbb{R}\times\mathcal{P}_3(\mathbb{R})\mapsto [0,\infty),$$  where the $3$-Wasserstein metric is used on the second coordinate, and
\begin{equation}\label{eq.ass5}
    | b(x,\mu)|\leq \| b\|_\infty,\qquad 0< \underline{\sigma_1} \leq \sigma_1(x,\mu)\leq \overline{\sigma_1},\quad  x\in\mathbb{R}^+,\ \mu\in\mathcal{P}_3(\mathbb{R})
\end{equation}    
\label{as.scalingdefaultvolfunc}    
\end{assumption}
\begin{assumption}[Initial Conditions] \ \\
\begin{itemize}
    \item   $(X^{1,N}_0,..,X^{N,N}_0)$ is an exchangeable $\mu_0$-chaotic array of random variables,  independent from  $(\epsilon^{i,N}_{k},\ i=0,\ldots,N,\ N\geq 1,\ k\geq 0)$ 
    \item Strict positivity and   moment condition:
    \begin{align}
\forall N\geq 1,     \forall i=1..N,  \quad X^{i,N}_0>0; && \sup_{i,N}\mathbb{E}\left|X^{i,N}_0\right|^4< \infty\nonumber
    \end{align}
\end{itemize}
 In particular $D^N_0=0$.
    \label{as.scalingdefaultinit}
\end{assumption} 
\begin{assumption}[Replacement] 
$\left\{\eta^{i,N}_{k},\ k\geq 0,\ 1\leq i\leq N\right\}$ are independent identically distributed positive random variables, independent of $(X^{i,N}_0,\  \epsilon^{0,N}_k,\  \epsilon^{i,N}_k,\ k\geq 0, 1\leq i\leq N,\ k\geq 0)$ and 
    \begin{align}
    \mathbb{E}\left[\left|\eta^{i,N}_k\right|^4\right]<\infty\nonumber
    \end{align}
    \label{as.scalingdefaultreplace}
\end{assumption}   
\begin{remark}
    We give an example where Assumptions \ref{as.scalingdefaultmoments} and \ref{as.scalingdefaulttail} are both satisfied. Fix $a>4$ and define 
    \begin{align}
        g_a(x):=\dfrac{(a-2)^{a/2}}{2a^{(a-2)/2}|x|^{a+1}},\quad |x|\geq \dfrac{\sqrt{a-2}}{\sqrt{a}}\nonumber
    \end{align}
Then $g_a$ is a density function. Let $\epsilon^{i,N}_k\overset{IID}{\sim}g_a$. Then, 
  \begin{align}
      \mathbb{P}\left[\epsilon^{i,N}_k\leq y\right]=\int_{-\infty}^y\dfrac{(a-2)^{a/2}}{2a^{(a-2)/2}|x|^{a+1}}dx=\dfrac{(a-2)^{a/2}}{2a^{a/2}|y|^a}, \quad y\leq -\dfrac{\sqrt{a-2}}{\sqrt{a}}\nonumber
  \end{align}
  which satisfies Assumption \ref{as.scalingdefaulttail} with the constant slowly varying function $L(z)=(a-2)^{a/2}/(2a^{a/2})$. Finally, as $a>4$, it is easy to see that the distribution corresponding to $g_a$ has a finite fourth moment. Further, the distribution $g_a$ has mean zero and variance $1$. Hence, Assumption \ref{as.scalingdefaultmoments} is satisfied.
\end{remark}
\subsection{Double Limits and Role of the Scaling Relation}

We highlight the importance of considering scaling limits for the system under Assumptions \ref{as.scalingdefaultcommnoise}-\ref{as.scalingdefaultreplace}. Here, we consider the $(N,\Delta)-$systems instead without any scaling relation between $N$ and $\Delta$.

For fixed $N$, conditional on the current states, exposures, default
count and the fresh common innovation, the default threshold for an
idiosyncratic innovation is of the form $-c_{k,i}^{N,\Delta}/\sqrt\Delta$,
where $c_{k,i}^{N,\Delta}$ is bounded above and bounded away from zero,
uniformly over the conditioning variables for sufficiently small
$\Delta$. By~\eqref{eq:tail-uniform}, the conditional default probability
is of order $\overline F_-(\Delta^{-1/2})$, uniformly in the history.
The probability of at least one default on $[0,T]$ is therefore bounded
by $C_TN\overline F_-(\Delta^{-1/2})/\Delta$, which tends to zero for
fixed $N$ since $a>4$ and $L$ is slowly varying.
For fixed $N\in\mathbb{N}$, this forces that defaults disappear in the limit $\Delta\to 0$. Then, the well-known approximation results for diffusion limits ( e.g. Kushner \cite{kushner1984approximation}) can be leveraged to show weak convergence in the space $D([0,T],\mathbb{R}^N)$ to the following mean-field system of diffusions which we refer to as the $N$-diffusion system.
\begin{align}
   &\ dX^{i,N}_t= X^{i,N}_t b(X^{i,N}_t,\mu^{N}_t)dt+\sigma_0\ X^{i,N}_tdW^{0,N}_t+\sigma_1\left(X^{i,N}_t,\mu^{N}_t\right) X^{i,N}_tdW^{i,N}_t, \ i=1,\ldots,N\nonumber
\end{align}
where $W^{j,N},\ j\geq 0$ are independent Brownian motions. The empirical distribution of the above particle system has a well studied McKean-Vlasov SPDE limit \cite{coghi2019stochastic}.
On the other hand, for fixed $\Delta$, it is clear that 
\begin{align}
    \inf_{i,N}\ \mathbb{P}\left[R^{i,N,\Delta}_0\leq 0\ | \ X^{j,N,\Delta}_0, j\leq N, \epsilon^{0,N,\Delta}_0\right]\geq c >0
\end{align}
It follows that $D^{N,\Delta}_1$ diverges as $N\to\infty$. 

Hence, the asymptotic behaviour of the default count is trivial when separate double limits are considered. However, we will show that this is not the case when there is a scaling relation between $N$ and $\Delta$.

\subsection{Asymptotic behaviour: stochastic PDE limits}
With heterogeneous exposures, the critical limit is described by the
joint distribution of firm value and exposure to a single default. Set
\[
 I:=[0,1-\epsilon],\qquad
 \mathsf E:=[0,\infty)\times I,\qquad \pi_x(x,u):=x,
\]
and define
\begin{equation}
 \Gamma_t^N:=\frac1N\sum_{i=1}^N
       \delta_{(X_{\lfloor t/\Delta_N\rfloor}^{i,N},\alpha_i)},
 \qquad \mu_t^{N}=(\pi_x)_\#\Gamma_t^N.
 \label{eq.heterogeneous.empirical}
\end{equation}
$\mu_t^{N}$ is the distribution of firm values at time $t$ and $ \Gamma_t^N$ is the joint distribution of firm values $X^i_t$ and single-default exposures $\alpha_i$.

The space $\mathcal P_3(\mathsf E)$ is equipped with the
$3$-Wasserstein metric associated with the Euclidean metric on
$\mathsf E$. Independence of the exposures and the initial values
implies that $\Gamma_0^N$ converges in probability to $\mu_0\otimes G$
in this space.

Write $\mathcal T(x,u):=((1-u)x,u)$.  We will show below that, in the critical scaling regime,
the limiting joint distribution formally satisfies
\begin{equation}
\begin{aligned}
 d\Gamma_t={}&
   (\mathcal T_\#\Gamma_{t-}-\Gamma_{t-})\,dJ_t
   -\sigma_0\partial_x(x\Gamma_{t-})\,dW_t\\
 &-\partial_x\bigl(xb(x,\mu_t)\Gamma_t\bigr)\,dt
   +\frac12\partial_{xx}\!\left(
x^2\bigl(\sigma_0^2+\sigma_1^2(x,\mu_t)\bigr)\Gamma_t
     \right)\,dt,
 \qquad \mu_t=(\pi_x)_\#\Gamma_t.
\end{aligned}
\label{eq.LimitSPDE}
\end{equation}
Here derivatives act only on the value coordinate, in the
distributional sense; no density is assumed. The Brownian motion $W$
represents common noise, and $J$ is a simple counting process with
predictable intensity
$\lambda_t=\kappa\langle\mu_{t-},\sigma_1^a(\cdot,\mu_{t-})\rangle$.
The following theorem gives the precise weak formulation and
describes all three regimes. Its proof is given in
Section~\ref{sec.scalingproof}.

\begin{theorem}[Scaling limits with heterogeneous exposures]
\label{thm.scalingdefaultrisk}
Suppose that
Assumptions~\ref{as.scalingdefaultcommnoise}--\ref{as.scalingdefaultreplace}
hold, with the exposures specified by
Assumption~\ref{as.scalingdefaultfgrowth}. Assume $\Delta_N\to0$
and define the reference tail probability and aggregate rare-event rate
\begin{equation}
 p_N^*:=\overline F_-(\Delta_N^{-1/2}),\qquad
 \kappa_N:=\frac{N}{\Delta_N}p_N^*
 \sim N\Delta_N^{a/2-1}L(\Delta_N^{-1/2}).
 \label{as.scalingdefaultscale}
\end{equation}
Define
\[
 W_t^N:=\sum_{(k+1)\Delta_N\le t}\sqrt{\Delta_N}\,\epsilon_k^{0,N},
 \qquad
 J_t^N:=\sum_{(k+1)\Delta_N\le t}D_k^N,
 \qquad 0\le t\le T,
\]
and let $\Gamma^N$ be given by \eqref{eq.heterogeneous.empirical}.
For every $T>0$, the following conclusions hold.

\begin{enumerate}
\item \textbf{Vanishing defaults: $\kappa_N\to0$.}
The sequence $(\Gamma^N,W^N,J^N)$ is tight in
\[
 D\!\left([0,T],\mathcal P_3(\mathsf E)\times\mathbb R\times\mathbb R\right).
\]
Every weak limit has the form $(\Gamma,W,0)$, where $W$ is a
Brownian motion relative to the joint limiting filtration and
$\Gamma_t=\mu_t\otimes G$.  $\mu$ starts from $\mu_0$, has continuous paths
in $\mathcal P_3([0,\infty))$ and satisfies,
for every $\varphi\in C_b^3(\mathbb R)$, almost surely for all
$t\in[0,T]$,
\begin{align}
 \langle\mu_t,\varphi\rangle-\langle\mu_0,\varphi\rangle
 &=\int_0^t
   \langle\mu_s,xb(x,\mu_s)\varphi'(x)\rangle\,ds\nonumber\\
 &\quad+\frac12\int_0^t
   \left\langle\mu_s,
   x^2\bigl(\sigma_0^2+\sigma_1^2(x,\mu_s)\bigr)\varphi''(x)
   \right\rangle\,ds\nonumber\\
 &\quad+\sigma_0\int_0^t
   \langle\mu_s,x\varphi'(x)\rangle\,dW_s,
 \qquad 0\le t\le T.
 \label{eq.scalingdefaultsubcritlim}
\end{align}

\item \textbf{Systemic collapse: $\kappa_N\to+\infty$.}
For every $t>0$,
\[
 J_t^N\xrightarrow{\mathbb P}+\infty.
\]
and firm values collapse to zero: $\mu_t=\delta_0$ for $t>0$.
For every $0<\tau<T$,
\begin{equation}
 \lim_{N\to\infty}
 \mathbb E\!\left[ \sup_{\tau\le t\le T} \mathcal W_4(\mu_t^{N},\delta_0)^4 \right]=0,\qquad \sup_{\tau\le t\le T}
 \mathcal W_3(\Gamma_t^N,\delta_0\otimes G)\xrightarrow{\mathbb P}0
 \label{eq.heterogeneous.systemiccollapse}
\end{equation}
and $(\Gamma^N,W^N)$
 converges weakly to $(\delta_0\otimes G,W)$ on $[\tau,T]$.

\item \textbf{Critical regime: $\kappa_N\to\kappa\in(0,\infty)$.}
The sequence $(\Gamma^N,W^N,J^N)$ is tight in
\[
 D\!\left([0,T],\mathcal P_3(\mathsf E)\times\mathbb R\times\mathbb R\right).
\]
Every weak limit $(\Gamma,W,J)$ satisfies the following properties,
with $\mu_t:=(\pi_x)_\#\Gamma_t$. Let $(\mathcal F_t)$ be the usual
augmentation of its joint natural filtration and let
$\mathcal G_t:=\mathcal F_t\vee\sigma(W_r:0\le r\le T)$,
with the usual augmentation.
\begin{enumerate}
\item $W$ is a Brownian motion relative to the joint limiting
filtration. The initial joint distribution is
$\Gamma_0=\mu_0\otimes G$, and the second marginal of $\Gamma_t$
is $G$ at every time.

\item $J$ is a simple counting process, with $J_0=0$ and
$(\mathcal G_t)$-intensity 
\begin{equation}
 \lambda_t
 =\Lambda(\mu_{t-}):=\kappa\left\langle\mu_{t-},
                  \sigma_1^a(\cdot,\mu_{t-})\right\rangle,
 \qquad
 \kappa:=\lim_{N\to\infty}\kappa_N.
 \label{eq.intensity}
\end{equation}

\item For every $\varphi\in C_b^3(\mathbb R)$, the value marginal
satisfies, almost surely for all $t\in[0,T]$,
\begin{align}
 \langle\mu_t,\varphi\rangle-\langle\mu_0,\varphi\rangle
 &=\int_0^t\int_{\mathsf E}
    \bigl[\varphi((1-u)x)-\varphi(x)\bigr]
    \,\Gamma_{s-}(dx,du)\,dJ_s\nonumber\\
 &\quad+\int_0^t
    \langle\mu_s,xb(x,\mu_s)\varphi'(x)\rangle\,ds+\sigma_0\int_0^t
\langle\mu_{s-},x\varphi'(x)\rangle\,dW_s\nonumber\\
 &\quad+\frac12\int_0^t
    \left\langle\mu_s,
x^2\bigl(\sigma_0^2+\sigma_1^2(x,\mu_s)\bigr)\varphi''(x)
    \right\rangle\,ds
 \qquad 0\le t\le T.
 \label{eq.scalingdefaultlimit}
\end{align}

\item Evolution of the
joint distribution of values and marks: For
$\psi(x,u)=\sum_{\ell=1}^m\varphi_\ell(x)h_\ell(u)$, with
$\varphi_\ell\in C_b^3(\mathbb R)$ and $h_\ell\in C(I)$, define
\[
 \mathcal L_\mu^x\psi(x,u)
 :=xb(x,\mu)\partial_x\psi(x,u)
   +\frac{x^2}{2}\bigl(\sigma_0^2+\sigma_1^2(x,\mu)\bigr)
        \partial_{xx}\psi(x,u).
\]
Then, almost surely for all $t\in[0,T]$,
\begin{align}
 \langle\Gamma_t,\psi\rangle
 -\langle\mu_0\otimes G,\psi\rangle
 &=\int_0^t
   \left\langle\Gamma_{s-},
     \psi((1-u)x,u)-\psi(x,u)
   \right\rangle\,dJ_s\nonumber\\
 &\quad+\int_0^t
   \langle\Gamma_s,\mathcal L_{\mu_s}^x\psi\rangle\,ds
   +\sigma_0\int_0^t
   \langle\Gamma_{s-},x\partial_x\psi\rangle\,dW_s.
 \label{eq.heterogeneous.markedlimit}
\end{align}
In particular, at a jump time of $J$,
\begin{equation}
 \Gamma_t=\mathcal T_\#\Gamma_{t-},
 \qquad
 \mathcal T(x,u):=((1-u)x,u).
 \label{eq.heterogeneous.jumpmap}
\end{equation}
\end{enumerate}
\end{enumerate}

If Assumptions~\ref{ass:effective-Lipschitz} and
\ref{ass:drift-one-sided} also hold, the limiting evolution has a
unique law in the vanishing-default and critical regimes, and the
corresponding full sequences converge weakly. In the critical regime,
this uniqueness assertion concerns the marked system
\eqref{eq.intensity} and
\eqref{eq.heterogeneous.markedlimit}.
\end{theorem}

\paragraph{Power-law scaling and slowly varying corrections}
If $\Delta_N\sim c_0N^{-\beta}$ for $c_0>0$ and $\beta>0$, then
\[
 \kappa_N\sim c_0^{(a-2)/2}N^{1-\beta(a-2)/2}
                      L(\Delta_N^{-1/2}).
\]
Since a positive slowly varying function and its reciprocal grow more
slowly than every positive power, the vanishing-default regime occurs
for $\beta>\beta_c:=2/(a-2)$ and systemic collapse for $0<\beta<\beta_c$.
At $\beta=\beta_c$, however, the limit of $\kappa_N$ depends on the
slowly varying factor. In the pure-power case
$L(z)\to c_{\rm tail}\in(0,\infty)$, the original critical scaling
is recovered with $\kappa=c_{\rm tail}c_0^{(a-2)/2}$.
More generally, a slowly varying correction to the time step may be
needed. For instance, if $L(z)\sim c(\log z)^\gamma$ for $c>0$ and
$\gamma\in\mathbb R$, then
\[
 \Delta_N\sim C N^{-2/(a-2)}(\log N)^{-2\gamma/(a-2)}
 \quad\Longrightarrow\quad
 \kappa_N\to cC^{(a-2)/2}(a-2)^{-\gamma}
\]
for every $C>0$. No power-law relation is needed in the theorem. If $\kappa_N$ does not
converge, the theorem applies along subsequences on which it has a limit
in $[0,\infty]$.

\begin{remark}
The measure $\mu_t$ is not sufficient for describing the evolution of the system:
its jump term depends on $\Gamma_{t-}$, because firm values and their single-default exposures $\alpha_i$ become dependent after default events. One cannot therefore
replace $\Gamma_t(dx,du)$ by $\mu_t(dx)G(du)$ or replace $u$ by its
mean. For $G=\delta_\alpha$, the joint equation reduces to the
homogeneous exposure model. Only $f_i(1)$ enters the critical limit;
multiple-default steps have vanishing probability.
\end{remark}

The following proposition gives a more detailed description of systemic
collapse when $\kappa_N\to+\infty$:
\begin{proposition}[Systemic collapse]
\label{pr.divergingcollapse}
Suppose that
Assumptions~\ref{as.scalingdefaultcommnoise}--\ref{as.scalingdefaultreplace}
hold, with   iid random exposures specified by
Assumption~\ref{as.scalingdefaultfgrowth}. In particular,
$\alpha_i=f_i(1)$ has common law $G$ with $G(\{0\})=0$.
Assume $\Delta_N\to0$ and $\kappa_N\to+\infty$, with $p_N^*$ and
$\kappa_N$ defined by~\eqref{as.scalingdefaultscale}.
Then, for every $0<\tau<T<\infty$, the distribution of firm values concentrates at zero, and
\begin{equation}
 \lim_{N\to\infty}
 \mathbb E\!\left[
    \sup_{\tau\le t\le T}
    \mathcal W_4(\mu_t^{N},\delta_0)^4
 \right]=0
 \label{eq.divergingcollapse.main}
\end{equation}
and for every $p\in[1,4]$,
\[
 \sup_{\tau\le t\le T}
 \mathcal W_p(\mu_t^{N},\delta_0)
 \xrightarrow{\mathbb P}0.
\]
\end{proposition}

\begin{proof}
Write $\delta:=\Delta_N$. The microscopic filtration
$\mathbb F^{k,N}$, defined in Section~\ref{sec.scalingproof},
includes the fixed exposures. Set
\[
 \mathcal F_k^N
 :=\mathbb F^{k,N},
 \qquad
 \mathcal H_k^N
 :=\mathcal F_k^N\vee\sigma(\epsilon_k^{0,N}).
\]
Set
\[
 b_{k,i}^N:=b(X_k^{i,N},\mu_{k\delta}^{N}),
 \quad
 v_{k,i}^N:=\sigma_1(X_k^{i,N},\mu_{k\delta}^{N}),
 \quad
 q_{k,i}^N:=1-f_i(D_k^N).
\]
By Assumption~\ref{as.scalingdefaultfgrowth},
$\epsilon\le q_{k,i}^N\le1$. All constants below are independent
of $N,k,i$ and the realised exposures. Constants indexed by
$h$ may depend on a fixed exposure threshold $h>0$.
We consider sufficiently large $N$ throughout.

Conditional on $\mathcal H_k^N$, the default threshold is
\[
 -\frac{q_{k,i}^N+b_{k,i}^N\delta
              +\sigma_0\sqrt\delta\,\epsilon_k^{0,N}}
        {v_{k,i}^N\sqrt\delta}.
\]
The numerator is at least $\epsilon/2$ for large $N$, uniformly
over the history, by the bounded drift and common-shock assumptions.
Writing $\overline\sigma:=\|\sigma_1\|_\infty$, regular variation
in~\eqref{eq:tail-uniform} therefore gives
\begin{equation}
 \mathbb P(R_k^{i,N}\le0\mid\mathcal H_k^N)
 \le
 \mathbb P\!\left(
    \epsilon^{i,N}_k\le
       -\frac{\epsilon}{2\overline\sigma\sqrt\delta}
 \right)
 \le Cp_N^*.
 \label{eq.divergingcollapse.defaultbound}
\end{equation}
The same bound holds conditional on $\mathcal F_k^N$.
Let
\[
 Z_{k,i}^N
 :=\sigma_0\epsilon_k^{0,N}
       +v_{k,i}^N\epsilon_k^{i,N},
 \qquad
 R_k^{i,N}=q_{k,i}^N+b_{k,i}^N\delta+\sqrt\delta\,Z_{k,i}^N.
\]
Conditional on $\mathcal F_k^N$, $Z_{k,i}^N$ is centred and has
uniformly bounded absolute moments of orders $2,3,4$. Expanding
the fourth power, the linear noise term vanishes and the remaining
noise terms have orders $\delta,\delta^{3/2},\delta^2$. Hence
\[
 \mathbb E[(R_k^{i,N})^4\mid\mathcal F_k^N]
 \le(q_{k,i}^N)^4+C\delta.
\]
Using the update rule, the independence of replacements, and
\eqref{eq.divergingcollapse.defaultbound}, we obtain
\begin{align}
 \mathbb E[(X_{k+1}^{i,N})^4\mid\mathcal F_k^N]
 &\le\bigl((q_{k,i}^N)^4+C\delta\bigr)(X_k^{i,N})^4
          +Cp_N^*\nonumber\\
 &\le\left(1-c(\alpha_i)\mathbf1_{\{D_k^N\ge1\}}
                      +C\delta\right)(X_k^{i,N})^4
          +Cp_N^*,
 \label{eq.divergingcollapse.conditionalmoment}
\end{align}
where $c(u):=1-(1-u)^4$.
The last inequality uses $f_i(0)=0$ and
$f_i(d)\ge\alpha_i$ for $d\ge1$, as specified in
Assumption~\ref{as.scalingdefaultfgrowth}.

We first establish a bound which does not require a lower bound on
$\alpha_i$. Set
\[
 V_{k,i}^N
 :=\bigl(1+b_{k,i}^N\delta+\sqrt\delta\,Z_{k,i}^N\bigr)_+,
 \qquad
 \bar V_{k,i}^N:=\mathbb E[V_{k,i}^N\mid\mathcal F_k^N],
\]
where $z_+:=\max\{z,0\}$. The same fourth-moment expansion gives
\[
 \mathbb E[(V_{k,i}^N)^4\mid\mathcal F_k^N]\le1+C\delta.
\]
Since $z_+\ge z$, and by conditional Jensen's inequality,
\[
 1-C\delta\le\bar V_{k,i}^N\le1+C\delta,
 \qquad
 \mathbb E\!\left[
   \left(\frac{V_{k,i}^N}{\bar V_{k,i}^N}\right)^4
       \Bigm|\mathcal F_k^N
 \right]\le1+C\delta.
\]
For $0\le\ell\le k\le K_N:=\lfloor T/\delta\rfloor$, define
\[
 P_{\ell,k}^{i,N}:=\prod_{j=\ell}^{k-1}V_{j,i}^N,
 \qquad
 M_{\ell,k}^{i,N}:=
       \prod_{j=\ell}^{k-1}\frac{V_{j,i}^N}{\bar V_{j,i}^N},
\]
with empty products equal to one. For fixed $\ell$, the process
$(M_{\ell,k}^{i,N})_{k\ge\ell}$ is a nonnegative martingale.
Iteration of the conditional fourth-moment bound and Doob's
$L^4$ inequality yield
\[
 \mathbb E\!\left[
     \max_{\ell\le k\le K_N}(M_{\ell,k}^{i,N})^4
       \Bigm|\mathcal F_\ell^N
 \right]\le C_T.
\]
Also
$P_{\ell,k}^{i,N}=M_{\ell,k}^{i,N}
\prod_{j=\ell}^{k-1}\bar V_{j,i}^N$
and the latter product is bounded by $e^{CT}$. Consequently,
\begin{equation}
 \mathbb E\!\left[
    \max_{\ell\le k\le K_N}(P_{\ell,k}^{i,N})^4
       \Bigm|\mathcal F_\ell^N
 \right]\le C_T.
\label{eq.divergingcollapse.productmaximal}
\end{equation}

Because $f_i\ge0$, one has $(R_k^{i,N})_+\le V_{k,i}^N$.
Between successive replacements, the firm's value is therefore
bounded by its value at the beginning of that interval multiplied
by the corresponding product $P$. Thus, pathwise,
\begin{align*}
 \max_{0\le k\le K_N}(X_k^{i,N})^4
 &\le (X_0^{i,N})^4
       \max_{0\le k\le K_N}(P_{0,k}^{i,N})^4 +\sum_{\ell=1}^{K_N}
       (\eta_\ell^{i,N})^4
       \mathbf1_{\{R_{\ell-1}^{i,N}\le0\}}
       \max_{\ell\le k\le K_N}(P_{\ell,k}^{i,N})^4.
\end{align*}
For $h\in(0,1-\epsilon)$, put
$L_i(h):=\mathbf1_{\{\alpha_i<h\}}$ and
$g_h:=G([0,h))$.
Multiply the preceding inequality by $L_i(h)$ and use
\eqref{eq.divergingcollapse.productmaximal}, conditioning at each
replacement time index $\ell$. Independence of the initial values
and replacements from the exposures gives
\[
 \mathbb E[L_i(h)(X_0^{i,N})^4]
       =g_h\mathbb E[(X_0^{i,N})^4],
\]
and, by \eqref{eq.divergingcollapse.defaultbound},
\[
 \mathbb E\!\left[
    L_i(h)(\eta_\ell^{i,N})^4
       \mathbf1_{\{R_{\ell-1}^{i,N}\le0\}}
 \right]
 \le Cg_hp_N^*.
\]
It follows that
\begin{equation}
 \mathbb E\!\left[
    L_i(h)\max_{0\le k\le K_N}(X_k^{i,N})^4
 \right]
 \le C_Tg_h\bigl(1+K_Np_N^*\bigr)
 \le C_Tg_h.
 \label{eq.divergingcollapse.smallexposures}
\end{equation}
Here $K_Np_N^*\le T p_N^*/\delta\to0$ by regular variation and $a>4$.
The constant is independent of $h$, because no contraction was
used in this step. In particular,
\begin{equation}
 \mathbb E\!\left[
   \sup_{0\le t\le T}\frac1N\sum_{i=1}^N
      \mathbf1_{\{\alpha_i<h\}}
      (X_{\lfloor t/\delta\rfloor}^{i,N})^4
 \right]\le C_TG([0,h)).
 \label{eq.divergingcollapse.lowpart}
\end{equation}

Fix $h\in(0,1-\epsilon)$ and set
$H_i(h):=\mathbf1_{\{\alpha_i\ge h\}}$ and
$c_h:=1-(1-h)^4>0$.
Choose $\ell_*>0$ so large that
\[
 \epsilon_k^{j,N}\le-\ell_*/\sqrt\delta
 \quad\Longrightarrow\quad R_k^{j,N}\le0
\]
uniformly in the history. This is possible since $q_{k,j}^N\le1$,
the drift and common innovations are bounded, and $v_{k,j}^N$ is
bounded away from zero. Define
\begin{equation}
 p_N:=\mathbb P(\epsilon_k^{j,N}\le-\ell_*/\sqrt\delta)
       \sim \ell_*^{-a}p_N^*,
 \qquad
 r_N:=1-(1-p_N)^{N-1}.
 \label{eq.divergingcollapse.forcedprobability}
\end{equation}
For $k\ge1$, let
\[
 A_{k-1}^{-i,N}
 :=\bigcup_{j\ne i}
     \{\epsilon_{k-1}^{j,N}\le-\ell_*/\sqrt\delta\}.
\]
Then $A_{k-1}^{-i,N}\subseteq\{D_k^N\ge1\}$ and its conditional
probability given $\mathcal H_{k-1}^N$ is $r_N$.
Conditional on this sigma-field, the exposures and previous states
are fixed. The event $A_{k-1}^{-i,N}$ depends only on the other
firms' fresh idiosyncratic shocks, whereas $X_k^{i,N}$ depends only
on firm $i$'s fresh shock and replacement. They are conditionally
independent, and $H_i(h)$ is already measurable. Therefore,
\begin{equation}
 \mathbb E\!\left[
    H_i(h)\mathbf1_{\{D_k^N\ge1\}}(X_k^{i,N})^4
 \right]
 \ge r_N\mathbb E[H_i(h)(X_k^{i,N})^4].
 \label{eq.divergingcollapse.decoupling}
\end{equation}
Let
\[
 m_{k,h}^N:=\frac1N\sum_{i=1}^N
               \mathbb E[H_i(h)(X_k^{i,N})^4].
\]
Multiply \eqref{eq.divergingcollapse.conditionalmoment} by $H_i(h)$,
use $c(\alpha_i)\ge c_h$ on this event, take expectations, and apply
\eqref{eq.divergingcollapse.decoupling}. Averaging over $i$ gives
\begin{equation}
 m_{k+1,h}^N
 \le(1-c_hr_N+C\delta)m_{k,h}^N+Cp_N^*,
 \qquad k\ge1.
 \label{eq.divergingcollapse.recursion}
\end{equation}
The estimate at $k=0$ and the initial moment bound  give
$\sup_Nm_{1,h}^N<\infty$.
The tail estimate gives
\begin{equation}
 r_N\asymp\min\{Np_N^*,1\},
 \qquad
 r_N/\delta\asymp
      \min\{\kappa_N,\delta^{-1}\}\longrightarrow\infty.
 \label{eq.divergingcollapse.rate}
\end{equation}
For fixed $h$, take $N$ large enough that $C\delta\le c_hr_N/2$.
Iteration of \eqref{eq.divergingcollapse.recursion} then yields
\begin{equation}
 m_{k,h}^N
 \le C_h e^{-c_hr_N(k-1)/2}
       +C_h\frac{p_N^*}{r_N},
 \qquad k\ge1.
 \label{eq.divergingcollapse.momentdecay}
\end{equation}
To control the supremum on $[\tau,T]$, we apply the maximal
moment estimate \eqref{eq.divergingcollapse.productmaximal} with starting
index $\ell=k_\tau:=\lfloor\tau/\delta\rfloor$, rather than
summing the one-time moment bounds over all grid points. Indeed, for
$k_\tau\le k\le K_N$, the same decomposition according to the last
replacement gives, pathwise,
\begin{align*}
 \max_{k_\tau\le k\le K_N}(X_k^{i,N})^4
 &\le (X_{k_\tau}^{i,N})^4
       \max_{k_\tau\le k\le K_N}(P_{k_\tau,k}^{i,N})^4\\
 &\quad+\sum_{\ell=k_\tau+1}^{K_N}
       (\eta_\ell^{i,N})^4\mathbf1_{\{R_{\ell-1}^{i,N}\le0\}}
       \max_{\ell\le k\le K_N}(P_{\ell,k}^{i,N})^4.
\end{align*}
Multiply by $H_i(h)$, condition at the starting index of each product
and apply~\eqref{eq.divergingcollapse.productmaximal} and
\eqref{eq.divergingcollapse.defaultbound}. Averaging over $i$ and
using the supremum of the average bounded by the average of the
suprema, we obtain
\begin{align}
 &\mathbb E\!\left[
   \sup_{\tau\le t\le T}\frac1N\sum_{i=1}^N
      H_i(h)(X_{\lfloor t/\delta\rfloor}^{i,N})^4
 \right]\le C_T m_{k_\tau,h}^N+C_T K_Np_N^*\nonumber\\
 &\qquad\le C_{h,T}\left[
       \exp\!\left(-\frac{c_h\tau r_N}{4\delta}\right)
       +\frac{p_N^*}{r_N}+\frac{p_N^*}{\delta}
       \right]\longrightarrow0.
 \label{eq.divergingcollapse.uniformbound}
\end{align}
Here $k_\tau-1\ge\tau/(2\delta)$ for sufficiently large $N$;
$r_N/\delta\to\infty$ by~\eqref{eq.divergingcollapse.rate};
$p_N^*/r_N\le C(N^{-1}+p_N^*)\to0$; and
$p_N^*/\delta\to0$ by regular variation. Thus no restriction on
how fast $\kappa_N$ diverges is required.

Since
$\mathcal W_4(\mu_t^{N},\delta_0)^4
 =N^{-1}\sum_i(X_{\lfloor t/\delta\rfloor}^{i,N})^4$,
split this sum according to $\alpha_i<h$ and $\alpha_i\ge h$.
Combining \eqref{eq.divergingcollapse.lowpart} and
\eqref{eq.divergingcollapse.uniformbound} gives, for every fixed $h$,
\[
 \limsup_{N\to\infty}
 \mathbb E\!\left[
    \sup_{\tau\le t\le T}
    \mathcal W_4(\mu_t^{N},\delta_0)^4
 \right]
 \le C_TG([0,h)).
\]
Finally, $G([0,h))\to G(\{0\})=0$ as $h\downarrow0$ by
Assumption~\ref{as.scalingdefaultfgrowth}. This proves
\eqref{eq.divergingcollapse.main}. The conclusions for $W_p$ follow
from $\mathcal W_p\le\mathcal W_4$ for $1\le p\le4$ and Markov's inequality.
\end{proof}

\begin{remark}[Initial layer]
\label{rem.divergingcollapse.initiallayer}
The convergence holds uniformly on each $[\tau,T]$ with $\tau>0$.
If $\mu_0\ne\delta_0$, the limiting values $\mu_t=\delta_0$ for
$t>0$ cannot be combined with $\mu(0)=\mu_0$ to give a
right-continuous path. Thus the conclusion is not convergence in
$D([0,T],\mathcal P_3([0,\infty)))$ with the prescribed initial
condition; there is an initial layer whose duration tends to zero.
\end{remark}
\subsection{Connection to extreme value theory}
The critical scaling in Theorem~\ref{thm.scalingdefaultrisk}
has a natural interpretation in terms of extreme value
theory~\cite[Section 4.5.1]{resnick2007heavy}.
Under Assumption~\ref{as.scalingdefaulttail}, in the critical
regime $\kappa_N\to\kappa\in(0,\infty)$, regular variation
implies that, for each $z>0$,
\[
 \frac{N}{\Delta_N}\overline F_-(z\Delta_N^{-1/2})
 =
 \kappa_N
 \frac{\overline F_-(z\Delta_N^{-1/2})}
      {\overline F_-(\Delta_N^{-1/2})}
 \longrightarrow \kappa z^{-a}.
\]
For $T>0$, define
\[
 M_N(T):=
 \max_{\substack{1\leq i\leq N\\
                 0\leq k<\lfloor T/\Delta_N\rfloor}}
 \left(-\sqrt{\Delta_N}\,\epsilon_k^{i,N}\right).
\]
Independence of the idiosyncratic innovations and the
preceding tail limit yield
\begin{align}
 \mathbb P(M_N(T)<z)
 &=
 \left(1-\overline F_-(z\Delta_N^{-1/2})\right)^{
 N\lfloor T/\Delta_N\rfloor}
 \nonumber\\
 &\longrightarrow \exp(-T\kappa z^{-a}),
 \qquad z>0.
 \label{eq:extreme-tail-limit}
\end{align}
Thus $M_N(T)$ converges in law to a Fr\'echet random
variable with shape parameter $a$ and scale parameter
$(T\kappa)^{1/a}$.

The critical scaling therefore corresponds to the regime
in which the largest negative idiosyncratic innovations,
measured in return units before multiplication by the
volatility, remain of order one. Although ordinary
idiosyncratic fluctuations give rise to diffusive dynamics,
these extreme innovations survive in the limit and trigger
aggregate jumps through the contagion mechanism.
\begin{remark}[Role of regular variation]\label{rem:regular-variation}
Regular variation plays a role beyond determining the critical
scaling relation. For a proportional contagion loss $\alpha\in(0,1)$,
the ratio
\[
\frac{F^-((1-\alpha)z)}{F^-(z)}
\longrightarrow (1-\alpha)^{-a}, \qquad z\to\infty,
\]
shows that contagion increases the one-step default probability
without changing its asymptotic order. Together with the bounds
on exposures and volatility, this ensures that, under critical
scaling, the conditional expected number of defaults per time
step remains of order $\Delta_N$, even immediately following
a default.
By contrast, for Gaussian idiosyncratic shocks,
\[
\frac{\Phi(-(1-\alpha)z)}{\Phi(-z)}
\sim \frac{1}{1-\alpha}
\exp\left(\frac{\alpha(2-\alpha)}{2}z^2\right)
\longrightarrow+\infty.
\]
In the constant-volatility model with zero drift and no common
shocks, a scaling yielding a finite positive arrival rate for
the first default then leads to a diverging expected number
of defaults at the following time step under homogeneous
exposures.
Assumption \ref{as.scalingdefaulttail} thus allows nonvanishing contagion losses
to coexist with isolated default events, without generating
instantaneous default cascades.
\end{remark}
\section{Proof of Theorem \ref{thm.scalingdefaultrisk}}
\label{sec.scalingproof}
We include the  exposures in the microscopic information:
\[
 \mathbb F^{k,N}:=\sigma\bigl(
    f_i:i\ge1;\ X_0^{i,N},\eta_j^{i,N}:j\le k,\ i\le N;
    \epsilon_j^{i,N}:j<k,\ 0\le i\le N
 \bigr).
\]
Write $\mathbb E^{k,N}$ for conditional expectation given this
sigma-field and set
$\mathcal H_k^N:=\mathbb F^{k,N}\vee\sigma(\epsilon_k^{0,N})$.

\begin{lemma}
\label{le.scalingdefaultproborder}
Under Assumptions~\ref{as.scalingdefaultcommnoise}--\ref{as.scalingdefaultreplace}
and $\Delta_N\to0$, with $p_N^*$ and $\kappa_N$ defined by
\eqref{as.scalingdefaultscale}, the following estimates hold uniformly
in the conditioning variables. If
$\sup_N\kappa_N<\infty$, then
\[
 \sup_{1\le i\le N}
 \mathbb P(R_k^{i,N}\le0\mid\mathcal H_k^N)
 \le C\frac{\Delta_N}{N},
 \qquad
 \mathbb P\!\left(\bigcup_{k\Delta_N\le T}\{D_k^N\ge2\}\right)
 \le C_T\Delta_N.
\]
If $\kappa_N\to\kappa\in(0,\infty)$, then, on $\{D_k^N\le1\}$,
\[
 \mathbb P(D_{k+1}^N=1\mid\mathcal H_k^N)
 =\kappa\left\langle\Gamma_{k\Delta_N}^N,
      \frac{\sigma_1^a(x,\mu_{k\Delta_N}^{N})}
           {(1-uD_k^N)^a}\right\rangle\Delta_N+o(\Delta_N).
\]
If $\kappa_N\to0$, then
$\mathbb P(D_{k+1}^N>0\mid\mathcal H_k^N)=o(\Delta_N)$ and
$\mathbb E[J_T^N]\to0$.
In the systemic-collapse regime $\kappa_N\to+\infty$,
$J_T^N\to+\infty$ in probability for every $T>0$.
\end{lemma}

\begin{proof}
Write $v_{k,i}^N:=\sigma_1(X_k^{i,N},\mu_{k\Delta_N}^{N})$ and
$p_{k,i}^N:=\mathbb P(R_k^{i,N}\le0\mid\mathcal H_k^N)$.
Conditional on $\mathcal H_k^N$, the default indicators are
independent. Set
\[
 c_{k,i}^N=\frac{1-f_i(D_k^N)+b(X_k^{i,N},\mu_{k\Delta_N}^{N})\Delta_N
                         +\sigma_0\sqrt{\Delta_N}\,\epsilon_k^{0,N}}
                 {v_{k,i}^N}.
\]
By the bounds on drift, volatility, common noise and exposure,
$c_{k,i}^N$ lies in a fixed compact subset of $(0,\infty)$ for all
sufficiently large $N$. Hence the uniform convergence in
\eqref{eq:tail-uniform} yields, uniformly in the history,
\begin{equation}
 p_{k,i}^N
 =\overline F_-(c_{k,i}^N\Delta_N^{-1/2})=p_N^*\left(\frac{(v_{k,i}^N)^a}{(1-f_i(D_k^N))^a}+o(1)\right).
 \label{eq.scalingdefault13}
\end{equation}
Indeed $c_{k,i}^N=(1-f_i(D_k^N))/v_{k,i}^N+O(\sqrt{\Delta_N})$
uniformly. The volatility and exposure bounds consequently give
\begin{equation}
 c p_N^*\le p_{k,i}^N\le C p_N^*.
 \label{eq.scalingdefault24}
\end{equation}
When $\kappa_N$ has a finite limit, using~\eqref{as.scalingdefaultscale},
we obtain
\begin{equation}
 p_{k,i}^N=
 \begin{cases}
 \displaystyle
 \frac{\kappa(v_{k,i}^N)^a}{(1-f_i(D_k^N))^a}
       \frac{\Delta_N}{N}+o(\Delta_N/N),
       &\kappa_N\to\kappa\in(0,\infty),\\[5pt]
 o(\Delta_N/N),&\kappa_N\to0.
 \end{cases}
 \label{eq.ithdefaultproborder}
\end{equation}
In particular, whenever $\sup_N\kappa_N<\infty$,
\begin{equation}
 \sup_{1\le i\le N}p_{k,i}^N\le C\frac{\Delta_N}{N}.
 \label{eq.scalingdefault23}
\end{equation}
Put $S_k^N:=\sum_i p_{k,i}^N$. Conditional independence gives
\[
 0\le S_k^N-\mathbb P(D_{k+1}^N=1\mid\mathcal H_k^N)
       \le(S_k^N)^2,
 \qquad
 \mathbb P(D_{k+1}^N\ge2\mid\mathcal H_k^N)
       \le\tfrac12(S_k^N)^2.
\]
In the critical regime, sum~\eqref{eq.ithdefaultproborder} over $i$
and use $f_i(D_k^N)=\alpha_iD_k^N$ on $\{D_k^N\le1\}$ to obtain
the stated expansion. In the vanishing regime, $S_k^N=o(\Delta_N)$
uniformly. Since $S_k^N=\mathbb E[D_{k+1}^N\mid\mathcal H_k^N]$,
summing these conditional expectations gives $\mathbb E[J_T^N]\to0$,
and $\mathbb P(D_{k+1}^N>0\mid\mathcal H_k^N)\le S_k^N$. If $\sup_N\kappa_N<\infty$,
$S_k^N=O(\Delta_N)$, so a union bound over
$K_N:=\lfloor T/\Delta_N\rfloor$ steps gives
\[
 \mathbb P\!\left(\bigcup_{k\Delta_N\le T}\{D_k^N\ge2\}\right)
 \le CK_N\Delta_N^2\le C_T\Delta_N.
\]

Finally, if $\kappa_N\to+\infty$, conditional independence and
\eqref{eq.scalingdefault24} imply, for each $\theta>0$,
\[
 \mathbb E[e^{-\theta D_{k+1}^N}\mid\mathcal H_k^N]
 =\prod_i\bigl(1-(1-e^{-\theta})p_{k,i}^N\bigr)
 \le e^{-c(1-e^{-\theta})Np_N^*}.
\]
The same bound holds conditional on $\mathbb F^{k,N}$.
Since $J_T^N=\sum_{k=1}^{K_N-1}D_k^N$, iteration gives, for $m\ge0$,
\[
 \mathbb P(J_T^N\le m)
 \le\exp\!\left(
     \theta m-c(1-e^{-\theta})N(K_N-1)p_N^*
    \right)\longrightarrow0,
\]
because $N(K_N-1)p_N^*\sim
T\kappa_N\to\infty$.
\end{proof}

\begin{proof}[Proof of Theorem~\ref{thm.scalingdefaultrisk}]
Write $K_N:=\lfloor T/\Delta_N\rfloor$.
All microscopic conditional expectations below include the fixed
exposures, as specified in $\mathbb F^{k,N}$.
We first treat the regimes $\kappa_N\to\kappa\in[0,\infty)$.

\medskip
\noindent\emph{1. Tightness of the joint empirical distribution.}
Set
\[
 A_k^N:=\mathbf1_{\{D_j^N\le1,\ 0\le j\le k\}},\qquad
 \hat J_t^N:=\sum_{(k+1)\Delta_N\le t}A_k^ND_k^N,
\]
and, for $k=\lfloor t/\Delta_N\rfloor$, define
\[
 \hat\Gamma_t^N:=\frac1N\sum_{i=1}^N
       \delta_{(A_k^NX_k^{i,N},\alpha_i)},\qquad
 \hat\mu_t^{N}:=(\pi_x)_\#\hat\Gamma_t^N.
\]
By Lemma~\ref{le.scalingdefaultproborder},
\[
 \mathbb P\bigl(A_k^N=0\text{ for some }k\le K_N\bigr)
 \le C_T\Delta_N\longrightarrow0.
\]
Theorem~\ref{thm.scalingdefaulttight} gives tightness of the
stopped triples $(\hat\Gamma^N,W^N,\hat J^N)$ in
$D([0,T];\mathcal P_3(\mathsf E)\times\mathbb R^2)$.
Since the stopped and original triples coincide on $[0,T]$
with probability tending to one, the original triples are tight
and have the same subsequential limits.

\medskip
\noindent\emph{2. Identification in the critical regime.}
Suppose $\kappa_N\to\kappa\in(0,\infty)$ and take any convergent subsequence.
Independence of the iid marks from the initial values, together
with chaoticity and the fourth-moment bound, gives
$\Gamma_0^N\to\mu_0\otimes G$ in probability in
$\mathcal P_3(\mathsf E)$.
The second marginal of $\Gamma_t^N$ and of $\hat\Gamma_t^N$ is
$G_N:=N^{-1}\sum_i\delta_{\alpha_i}$ at every time. Since
$G_N\to G$ almost surely, the limiting second marginal is $G$.

Proposition~\ref{prop.scalingdefault} gives
\eqref{eq.heterogeneous.markedlimit} for the stated tensor tests.
On the event of a single default the exposure of label $i$ is
$\alpha_i$, so the limiting jump is precisely
$\Gamma_t=\mathcal T_\#\Gamma_{t-}$. Taking tests independent of
$u$ gives~\eqref{eq.scalingdefaultlimit}.

Proposition~\ref{prop.scalingdefaultindepincrem} identifies $W$ as
a Brownian motion in the joint natural filtration and $J$ as a
simple counting process with intensity~\eqref{eq.intensity}, also
after adjoining the entire common-noise path. To see why this
intensity contains no additional exposure factor, note that
\[
 \mathbb E\!\left[
    \Delta_N\sum_{k<K_N}A_k^N\mathbf1_{\{D_k^N=1\}}
 \right]\le C_T\Delta_N\longrightarrow0.
\]
The leading term of the enhanced one-step intensity following a
default is bounded uniformly by $\kappa\|\sigma_1\|_\infty^a\epsilon^{-a}$,
and the remainder is uniformly $o(1)$.
Its contribution to the compensator therefore vanishes.
On $\{D_k^N=0\}$ all exposures are zero, and the leading
one-step intensity is
$\kappa\langle\mu_{k\Delta_N}^{N},
                  \sigma_1^a(\cdot,\mu_{k\Delta_N}^{N})\rangle$.
This proves all the critical-regime assertions for subsequential
limits.

\medskip
\noindent\emph{3. The vanishing-default regime.}
If $\kappa_N\to0$, Lemma~\ref{le.scalingdefaultproborder} gives
$\mathbb E[J_T^N]\to0$, hence every limit has $J\equiv0$.
The marked equation with $J=0$, together with the moment bound,
implies continuity in $\mathcal P_3(\mathsf E)$.

It remains to show that values and marks remain independent in
the limit. Construct an auxiliary system $\bar X^{i,N}$ with zero
exposures and the same initial values, shocks and
replacements. Its values are independent of the marks, and it
agrees with the original value system on $\{J_T^N=0\}$.
For bounded $\varphi$ and $h$, conditional on the auxiliary values,
\[
 Q_t^N:=\frac1N\sum_{i=1}^N
       \varphi(\bar X_{\lfloor t/\Delta_N\rfloor}^{i,N})
       \bigl(h(\alpha_i)-\langle G,h\rangle\bigr)
\]
has mean zero and conditional variance at most
$\|\varphi\|_\infty^2\operatorname{Var}_G(h)/N$.
Therefore $Q_t^N\to0$ in probability at every fixed $t$.
The agreement event transfers this conclusion to the original
system. Passing to the limit on rational times and on countable
determining families of continuous tests, then using continuity,
gives $\Gamma_t=\mu_t\otimes G$ for every $t$ almost surely.
Taking $h\equiv1$ in the marked equation yields
\eqref{eq.scalingdefaultsubcritlim}.

\medskip
\noindent\emph{4. Systemic collapse.}
If $\kappa_N\to+\infty$, Lemma~\ref{le.scalingdefaultproborder}
gives $J_t^N\to+\infty$ in probability for each $t>0$.
Proposition~\ref{pr.divergingcollapse} proves
\eqref{eq.heterogeneous.systemiccollapse} under
Assumption~\ref{as.scalingdefaultfgrowth}, without a deterministic
positive lower bound on the exposures.
Coupling $(X_k^{i,N},\alpha_i)$ with $(0,\alpha_i)$ gives
\[
 \mathcal W_3(\Gamma_t^N,\delta_0\otimes G)
 \le \mathcal W_3(\mu_t^{N},\delta_0)+\mathcal W_3(G_N,G).
\]
The first term tends to zero uniformly on each $[\tau,T]$,
$\tau>0$, in probability; the second tends to zero almost surely
because $I$ is compact. The functional central limit theorem for
$W^N$ and Slutsky's theorem give the asserted joint convergence on
$[\tau,T]$. If $\mu_0\ne\delta_0$, right continuity at zero rules
out a path limit on $[0,T]$ having the prescribed initial value
and equal to $\delta_0$ at every positive time.

\medskip
\noindent\emph{5. Uniqueness and convergence of the full sequence.}
Assume additionally~\ref{ass:effective-Lipschitz} and
\ref{ass:drift-one-sided}. In both the critical and the
vanishing-default regimes, every subsequential limit identified
above is a weak measure-valued solution in the sense of
Definition~\ref{def:mv-solution}, with initial joint distribution
$\mu_0\otimes G$ and the corresponding value of $\kappa$
in~\eqref{eq.kappa}. In the critical regime the intensity assertion
in the enlarged filtration in particular gives the intensity in
the joint natural filtration, by predictability and the tower
property. In the vanishing-default regime, $J\equiv0$ and
$\Gamma_t=\mu_t\otimes G$.
Theorem~\ref{thm:uniqueness-36}(iii) establishes joint uniqueness
in law in the entire weak solution class. Tightness and
identification of subsequential limits therefore imply weak
convergence of the full sequence $(\Gamma^N,W^N,J^N)$ in both
regimes.
\end{proof}

\begin{proposition}
\label{prop.scalingdefault}
Suppose that $\sup_N\kappa_N<\infty$. Every weak limit $(\Gamma,W,J)$
of $(\hat\Gamma^N,W^N,\hat J^N)$ in
$D([0,T],\mathcal P_3(\mathsf E)\times\mathbb R\times\mathbb R)$
satisfies $\Gamma_0=\mu_0\otimes G$ and, for every finite sum
$\psi(x,u)=\sum_{\ell=1}^m\varphi_\ell(x)h_\ell(u)$ with
$\varphi_\ell\in C_b^3(\mathbb R)$ and $h_\ell\in C(I)$,
\begin{align*}
 \langle\Gamma_t,\psi\rangle-\langle\mu_0\otimes G,\psi\rangle
&=\int_0^t\langle\Gamma_{s-},\psi\circ\mathcal T-\psi\rangle\,dJ_s+\int_0^t\langle\Gamma_s,\mathcal L_{\mu_s}^x\psi\rangle\,ds
   +\sigma_0\int_0^t
\langle\Gamma_{s-},x\partial_x\psi\rangle\,dW_s
\end{align*}
almost surely for $ 0\le t\le T$, where $\mu_t=(\pi_x)_\#\Gamma_t$.
In particular, $\mu$ satisfies~\eqref{eq.scalingdefaultlimit}.
\end{proposition}
The proof of Proposition~\ref{prop.scalingdefault} uses the following
continuity lemma.
\begin{lemma}[Continuity of marked integral functionals]
\label{le.scalingdefaultsecmomentcont}
Let $H:\mathsf E\times\mathcal P_3([0,\infty))\to\mathbb R$
be jointly continuous and satisfy
$|H(x,u,m)|\le C(1+x^2)$ for all $(x,u,m)$.
Then
\[
 F_H(\gamma):=\int_{\mathsf E}
       H(x,u,(\pi_x)_\#\gamma)\,\gamma(dx,du)
\]
is continuous on $\mathcal P_3(\mathsf E)$.
Moreover, if $(\gamma^n,a^n)\to(\gamma,a)$ in
$D([0,T];\mathcal P_3(\mathsf E)\times\mathbb R^d)$
with the Skorokhod $J_1$ topology, then, for any finite collection
$H_1,\ldots,H_m$ satisfying the same conditions,
\[
 \bigl(F_{H_1}(\gamma^n),\ldots,F_{H_m}(\gamma^n),a^n\bigr)
 \longrightarrow
 \bigl(F_{H_1}(\gamma),\ldots,F_{H_m}(\gamma),a\bigr)
 \quad\text{in }D([0,T];\mathbb R^{m+d}).
\]
\end{lemma}
The proof is given in Appendix~\ref{appendix.C}.

\begin{proof}[Proof of Proposition~\ref{prop.scalingdefault}]
Apply the Taylor expansion and martingale decomposition of
Appendix~\ref{appendix.C} to
$\psi(x,u)=\varphi(x)h(u)$. Since the mark is fixed, all derivatives
are in $x$. On $\{D_k^N\le1\}$ the exposure is
$f_i(D_k^N)=\alpha_iD_k^N$. The coefficient of the jump
$A_k^ND_k^N$ is
\[
 \frac1N\sum_i h(\alpha_i)
   \bigl[\varphi((1-\alpha_i)A_k^NX_k^{i,N})
             -\varphi(A_k^NX_k^{i,N})\bigr]
 =\langle\hat\Gamma_{k\Delta_N}^N,\psi\circ\mathcal T-\psi\rangle.
\]
The replacement, idiosyncratic-martingale and Taylor remainder
estimates are unchanged apart from factors of $\|h\|_\infty$;
the exposures are uniformly bounded by $1-\epsilon$.
The common-noise term and drift terms give the three terms in the
stated equation, using Lemma~\ref{le.scalingdefaultsecmomentcont}.
Linearity gives the result for finite sums. Taking $h\equiv1$
gives~\eqref{eq.scalingdefaultlimit}, and taking $\varphi\equiv1$
shows that the mark marginal remains $G$.
\end{proof}

The following proposition identifies the limiting common noise and
the compensator of the aggregate default process.
\begin{proposition}
\label{prop.scalingdefaultindepincrem}
Suppose that $\kappa_N\to\kappa\in[0,\infty)$, and let $(\Gamma,J,W)$ be a weak
limit of $(\hat\Gamma^N,\hat J^N,W^N)$. Write
$\mu_t=(\pi_x)_\#\Gamma_t$, and let $(\mathcal F_t)$ and
$(\mathcal G_t)$ be the usual augmentations of
\[
 \mathcal F_t:=\sigma(\Gamma_s,J_s,W_s:s\le t),\qquad
 \mathcal G_t:=\mathcal F_t\vee\sigma(W_r:0\le r\le T).
\]
Then $W$ is an $(\mathcal F_t)$-Brownian motion. In the critical
regime, $J$ is a simple $(\mathcal G_t)$-counting process with
predictable intensity~\eqref{eq.intensity}. In the vanishing-default
regime, $J\equiv0$.
\end{proposition}

\begin{proof}
Use the shifted processes
\[
 Z_k^{i,N}:=(1-f_i(D_k^N))X_k^{i,N},\qquad
 \hat\Gamma_t^{Z,N}:=\frac1N\sum_i\delta_{(A_k^NZ_k^{i,N},\alpha_i)},
 \qquad \hat I_t^N:=\sum_{j\Delta_N\le t}A_j^ND_j^N,
\]
where $k=\lfloor t/\Delta_N\rfloor$, and put
$\hat\mu_t^{Z,N}:=(\pi_x)_\#\hat\Gamma_t^{Z,N}$.
The time change of Lemma~\ref{le.shifteddistance}, matching identical
marks, shows that $(\hat\Gamma^{Z,N},\hat I^N,W^N)$ has the same
weak limits as $(\hat\Gamma^N,\hat J^N,W^N)$.

For $g\in C_b^3(\mathbb R)$, boundedness of the common innovations
and Taylor's formula give
\[
 \frac1{\Delta_N}\mathbb E\!\left[
   g(W_{(k+1)\Delta_N}^N)-g(W_{k\Delta_N}^N)
      \mid\mathbb F^{k,N}\right]
 =\frac12g''(W_{k\Delta_N}^N)+O(\sqrt{\Delta_N}).
\]
Pass the associated martingale identities to the joint weak limit,
testing against bounded continuous functions of its past, as in
\cite[Chapter~3, Theorem~2.8]{kushner1984approximation}.
Thus $g(W_t)-\frac12\int_0^tg''(W_s)\,ds$ is an
$(\mathcal F_t)$-martingale. Continuity of $W$ follows from the
vanishing common-noise increments, so $W$ is an
$(\mathcal F_t)$-Brownian motion.

In the critical regime, set
\[
 \mathbb G^{k,N}:=\mathbb F^{k,N}\vee
       \sigma(\epsilon_l^{0,N}:(l+1)\Delta_N\le T).
\]
Conditional on this sigma-field, fresh idiosyncratic shocks remain
independent. For $\phi\in C_b(\mathbb R)$,
Lemma~\ref{le.scalingdefaultproborder} yields
\begin{align*}
 &\frac1{\Delta_N}\mathbb E\!\left[
    \phi(\hat I_{(k+1)\Delta_N}^N)-\phi(\hat I_{k\Delta_N}^N)
       \mid\mathbb G^{k,N}\right]\\
 &\quad=A_k^N\bigl[\phi(\hat I_{k\Delta_N}^N+1)
                         -\phi(\hat I_{k\Delta_N}^N)\bigr]
       \Bigg\{\kappa\left\langle\hat\mu_{k\Delta_N}^{Z,N},
          \sigma_1^a(\cdot,\hat\mu_{k\Delta_N}^{Z,N})\right\rangle
            \mathbf1_{\{D_k^N=0\}}\\
 &\hspace{47mm}
       +\kappa\left\langle\hat\Gamma_{k\Delta_N}^N,
          \frac{\sigma_1^a(x,\hat\mu_{k\Delta_N}^{N})}{(1-u)^a}
         \right\rangle\mathbf1_{\{D_k^N=1\}}\Bigg\}+o(1).
\end{align*}
Here $\hat\mu^{N}=(\pi_x)_\#\hat\Gamma^N$, and it equals
$\hat\mu^{Z,N}$ when $D_k^N=0$.
The second coefficient is uniformly bounded because $1-u\ge\epsilon$.
Moreover,
\[
 \mathbb E\!\left[
   \Delta_N\sum_{k\Delta_N\le T}A_k^N\mathbf1_{\{D_k^N=1\}}
 \right]\le C_T\Delta_N\longrightarrow0,
\]
and the probability of stopping tends to zero.
Thus only the $D_k^N=0$ intensity contributes in the limit.
Passing the martingale identities to the limit, now also testing
against bounded continuous functions of the full common-noise
path, shows that
\[
 \phi(J_t)-\phi(J_0)
   -\int_0^t\lambda_s\bigl[\phi(J_{s-}+1)-\phi(J_{s-})\bigr]\,ds
\]
is an $(\mathcal G_t)$-martingale. The processes $\hat I^N$ have unit
jumps and uniformly bounded conditional jump rates; their Skorokhod
limits are simple counting processes. Localization with truncated
linear tests, using boundedness of $\lambda$, gives that
$J_t-\int_0^t\lambda_s\,ds$ is an $(\mathcal G_t)$-martingale.
This identifies the  intensity.

In the vanishing-default regime,
Lemma~\ref{le.scalingdefaultproborder} gives
$\mathbb E[\hat J_T^N]\le\mathbb E[J_T^N]\to0$, so $J\equiv0$.
\end{proof}

%% file: Section5.tex
\section{Uniqueness of the SPDE solution}\label{sec.uniqueness}
Dumitrescu, Øksendal and Sulem \cite{dumitrescu2018stochastic} establish well-posedness and stochastic maximum principles for Hilbert space-valued mean-field SPDEs with Brownian and Poisson noise. Their  assumptions do not directly cover our setting, which concerns a measure-valued stochastic evolution equation with measure-dependent coefficients and jump intensity. In this section we establish uniqueness and a conditional McKean–Vlasov representation for our equation under the assumptions of the model, using in particular the conditional superposition theorem of Lacker, Shkolnikov and Zhang \cite{LackerShkolnikovZhang2023}.

Throughout this section, let $E=\mathbb R$ or $E=[0,\infty)$,
$I=[0,1-\epsilon]$, and $\mathsf E=E\times I$.
The application to Theorem~\ref{thm.scalingdefaultrisk} uses
$E=[0,\infty)$, the natural state space for firm value.
The coefficient assumptions are imposed on the chosen value space $E$.
We write $\pi_x(x,u)=x$, $\pi_u(x,u)=u$, and
\[
 \mu_t=(\pi_x)_\#\Gamma_t,\qquad
 \mathcal T(x,u)=((1-u)x,u).
\]
The state variable is the joint distribution
$\Gamma_t\in\mathcal P_3(\mathsf E)$ of firm value and fixed exposure,
with $(\pi_u)_\#\Gamma_t=G$. Its initial value is a deterministic
$\Gamma_0\in\mathcal P_3(\mathsf E)$ with second marginal $G$;
in Theorem~\ref{thm.scalingdefaultrisk}, $\Gamma_0=\mu_0\otimes G$.

We study the joint equation~\eqref{eq.heterogeneous.markedlimit} which implies~\eqref{eq.scalingdefaultlimit}. Define
\[
 \mathcal D_3:=\operatorname{span}
 \{\varphi(x)h(u):\varphi\in C_b^3(\mathbb R),\ h\in C(I)\}.
\]
All derivatives below act only on $x$.
Tensor tests determine the joint distribution. By approximation
on compact sets and moment localization, the weak equation also
holds for bounded continuous tests having bounded continuous
first three derivatives in $x$. In particular, it applies to
the rescaled tests used below and to restrictions of
$C_c^\infty(\mathbb R^2)$ functions.

Throughout the critical and vanishing-default regimes, set
\begin{equation}\label{eq.kappa}
 \kappa:=\lim_{N\to\infty}\kappa_N\in[0,\infty),
 \qquad \kappa_N=\frac{N}{\Delta_N}\overline F_-(\Delta_N^{-1/2}),
\end{equation}
where $\kappa_N$ is defined in~\eqref{as.scalingdefaultscale}.
The critical regime corresponds to $\kappa>0$ and the
vanishing-default regime to $\kappa=0$.
The finite-intensity equation considered here does not describe
the systemic-collapse regime.

For a continuous function $c:I\to(0,\infty)$, define
\[
 S_c(x,u)=(c(u)x,u),\qquad
 \Theta_c\nu=(S_c)_\#\nu,\qquad
 m_c(\nu)=(\pi_x)_\#\Theta_c\nu.
\]
If $\nu,\eta$ have second marginal $G$, a coupling with equal
exposure coordinates can be written as $\pi(dx,dy,du)$, with
$(x,u)$-marginal $\nu$ and $(y,u)$-marginal $\eta$. Such couplings
exist by disintegration, and each satisfies
\begin{equation}
 \begin{aligned}
 W_3(m_c(\nu),m_c(\eta))^3
 &\le\int |c(u)(x-y)|^3\,\pi(dx,dy,du)\\
 &\le\|c\|_\infty^3\int|x-y|^3\,\pi(dx,dy,du).
 \end{aligned}
 \label{U.1}
\end{equation}
This replaces the scalar dilation identity in the
homogeneous-exposure case.
For a value distribution $m\in\mathcal P_3(E)$, put
\begin{equation}
 \Lambda(m):=\kappa\int_E\sigma_1^a(x,m)\,m(dx).
 \label{U.2}
\end{equation}
Thus the intensity associated with a joint distribution $\Gamma$
is $\Lambda((\pi_x)_\#\Gamma)$.

In addition to Assumption~\ref{as.scalingdefaultvolfunc}, we use
conditions on the effective coefficients
$\widehat\sigma(x,m)=x\sigma_1(x,m)$ and
$\widehat b(x,m)=xb(x,m)$.
\begin{assumption}
\label{ass:effective-Lipschitz}
There exists $L_*<\infty$ such that
\begin{equation}
 |\widehat\sigma(x,m)-\widehat\sigma(y,n)|
 \le L_*\bigl(|x-y|+W_3(m,n)\bigr)
 \label{eq.growthcondition}
\end{equation}
for $x,y\in E$ and $m,n\in\mathcal P_3(E)$.
\end{assumption}
Write $M=\|\sigma_1\|_\infty$.
\begin{remark}
\label{rem:extra-assumption}
Assumption~\ref{ass:effective-Lipschitz} does not follow from
Assumption~\ref{as.scalingdefaultvolfunc}, which gives only
\[
 |x\sigma_1(x,m)-y\sigma_1(y,n)|
 \le M|x-y|+L|y|\bigl(|x-y|+W_3(m,n)\bigr).
\]
The extra factor $|y|$ cannot generally be removed. The stronger
condition is used in the uniqueness estimate, whereas conditional
superposition requires the integrability verified below.
\end{remark}
\begin{assumption}[One-sided bound for the effective drift]
\label{ass:drift-one-sided}
Write $\|m\|_3=(\int_E|x|^3m(dx))^{1/3}$.
There is a nondecreasing map $R\mapsto K_R\ge0$ such that
\begin{equation}
 (x-y)\bigl(xb(x,m)-yb(y,m)\bigr)\le K_R|x-y|^2
 \label{eq:effective-drift-one-sided}
\end{equation}
for $x,y\in E$ and $\|m\|_3\le R$.
\end{assumption}
If $L_b$ is a joint Lipschitz constant for $b$, then
\begin{equation}
 |\widehat b(x,m)-\widehat b(x,n)|
 \le L_b|x|W_3(m,n).
 \label{eq:weighted-drift-law}
\end{equation}
No global Lipschitz bound in the measure variable is needed.

\begin{remark}[Examples and scope of the drift condition]
\label{rem:drift-examples}
Global joint Lipschitz continuity of $\widehat b$ is a stronger
sufficient condition. On $E=[0,\infty)$, it suffices that
$x\mapsto b(x,m)$ is nonincreasing: for $x\ge y\ge0$,
\[
 xb(x,m)-yb(y,m)
 =(x-y)b(x,m)+y(b(x,m)-b(y,m))
 \le (x-y)b(0,m).
\]
For example, $b(x,m)=b_0+c\tanh(m_1(m)-x)$, with $c>0$ and
$m_1(m)=\int_E y\,m(dy)$, is bounded, jointly Lipschitz, and
satisfies this condition.
The affine rate $b(x,m)=b_0+c(m_1(m)-x)$ also satisfies
\begin{equation}
 \begin{aligned}
 (x-y)(\widehat b(x,m)-\widehat b(y,m))
 &=\bigl[b_0+cm_1(m)-c(x+y)\bigr]|x-y|^2\\
 &\le(b_0^++cR)|x-y|^2,\qquad \|m\|_3\le R,\quad x,y\ge0.
 \end{aligned}
 \label{eq:affine-drift-one-sided}
\end{equation}
This last example illustrates the one-sided condition; its
unbounded rate does not satisfy the boundedness requirement in
Assumption~\ref{as.scalingdefaultvolfunc}.
\end{remark}

\subsection{Weak measure-valued solutions}

\begin{definition}
\label{def:mv-solution}
A weak measure-valued solution with initial joint distribution
$\Gamma_0$ consists of a filtered probability space satisfying the
usual conditions, an adapted process
$\Gamma\in D([0,T];\mathcal P_3(\mathsf E))$, a Brownian motion
$W$, and an adapted simple counting process $J$ with $J_0=0$,
such that $\Gamma$ starts from $\Gamma_0$,
$J$ has predictable intensity $\Lambda(\mu_{t-})$, where
$\mu_t=(\pi_x)_\#\Gamma_t$, and, for every $\psi\in\mathcal D_3$,
almost surely for all $t\in[0,T]$,
\begin{equation}
 \begin{aligned}
 \langle\Gamma_t,\psi\rangle-\langle\Gamma_0,\psi\rangle
 ={}&\int_0^t
       \langle\Gamma_{s-},\psi\circ\mathcal T-\psi\rangle\,dJ_s +\sigma_0\int_0^t       \langle\Gamma_{s-},x\partial_x\psi\rangle\,dW_s\\
 &+\int_0^t\left\langle\Gamma_s,
       xb(x,\mu_s)\partial_x\psi
       +\tfrac12x^2(\sigma_0^2+\sigma_1^2(x,\mu_s))
                                      \partial_{xx}\psi\right\rangle ds.
 \end{aligned}
 \label{U.5}
\end{equation}
All Brownian and intensity assertions in this definition refer
to the given filtration. Testing with $\psi(x,u)=h(u)$ shows
that $(\pi_u)_\#\Gamma_t=G$ at every time.
\end{definition}

For the Poisson formulation, let $N(ds,dz)$ be a Poisson random
measure on $(0,T]\times(0,\bar\lambda]$, with intensity $ds\,dz$,
where $\bar\lambda=\kappa M^a$, independent of $W$. Set
\begin{equation}
 J_t^\Gamma
 :=\int_{(0,t]\times(0,\bar\lambda]}
       \mathbf1_{\{z\le\Lambda((\pi_x)_\#\Gamma_{s-})\}}\,N(ds,dz).
 \label{U.7}
\end{equation}
When $\kappa=0$ this integral is zero. Compatibility means that
the future increments of the pair $(W,N)$ are independent of the
joint past of the drivers and solution.

\begin{lemma}[Compatible Poisson representation]
\label{lem:compatible-poisson-representation}
Let $(\Omega,\mathcal F,(\mathcal F_t)_{0\le t\le T},\mathbb P)$
be a filtered probability space satisfying the usual conditions,
supporting an $(\mathcal F_t)$-Brownian motion $W$ and an adapted
simple counting process $J$, with $J_0=0$ and predictable intensity
$\lambda$ such that $0\le\lambda_t\le\bar\lambda<\infty$.
On an extension with filtration $(\widehat{\mathcal F}_t)$ there
exists a Poisson random measure $N$ on $(0,T]\times(0,\bar\lambda]$
with intensity $ds\,dz$, independent of $W$, such that the future
increments of $(W,N)$ are independent of $\widehat{\mathcal F}_t$
at every time $t$ and
\begin{equation}
 J_t=\int_{(0,t]\times(0,\bar\lambda]}
          \mathbf1_{\{z\le\lambda_s\}}\,N(ds,dz),
 \qquad 0\le t\le T,
 \label{eq:poisson-embedding}
\end{equation}
almost surely. The extended filtration preserves the Brownian
property of $W$ and the intensity of $J$.
\end{lemma}

\begin{proof}
The case $\bar\lambda=0$ is immediate. Otherwise, let $(\tau_j)$
be the successive jump times of $J$. Boundedness of the intensity
implies $J_T<\infty$ almost surely, and the compensator identity
implies that almost surely $J$ has no jumps on the predictable
set $\{\lambda=0\}$.
On a product extension, take independent uniform random variables
$(V_j)_{j\ge1}$ on $(0,1)$ and a Poisson random measure $\Pi$ on
$(0,T]\times(0,\bar\lambda]$ with intensity $ds\,dz$, independent
of one another and of $\mathcal F_T$. Reveal $V_j$ at $\tau_j$
and $\Pi$ progressively, and let $(\widehat{\mathcal F}_t)$ be the
usual augmentation of the resulting filtration.
The original martingales remain martingales in this filtration:
indeed, they remain so even when the independent auxiliary
randomness is adjoined at time zero.
In particular, $W$ remains Brownian and $J$ retains its intensity.
Set
\[
 N^{(1)}(ds,dz)=\sum_{\tau_j\le T}
          \delta_{(\tau_j,\lambda_{\tau_j}V_j)}(ds,dz),
 \qquad
 N^{(2)}(ds,dz)=\mathbf1_{\{z>\lambda_s\}}\Pi(ds,dz).
\]
By predictable marking, using that each mark is independent of
the past and of the unmarked process, the compensator of
$N^{(1)}$ in the progressively enlarged filtration is
\[
 \lambda_s\,ds\int_0^1\delta_{\lambda_s v}(dz)\,dv
     =\mathbf1_{\{0<z\le\lambda_s\}}\,ds\,dz.
\]
The compensator of $N^{(2)}$ is
$\mathbf1_{\{\lambda_s<z\le\bar\lambda\}}\,ds\,dz$,
by predictability of the thinning and independence of $\Pi$.
The two measures almost surely have no simultaneous atoms in time,
since $\Pi$ is independent of $J$ and has diffuse time intensity.
Thus $N:=N^{(1)}+N^{(2)}$ is simple in time and has compensator
$ds\,dz$ in $(\widehat{\mathcal F}_t)$.

To verify joint compatibility, fix $\theta\in\mathbb R$ and a
bounded deterministic real-valued Borel function $g$ on
$(0,\bar\lambda]$. It\^o's formula and the vanishing covariation
between continuous and purely discontinuous local martingales
show that
\[
 Z_t=\exp\left\{i\theta W_t+\tfrac12\theta^2t
       +i\int_{(0,t]\times(0,\bar\lambda]}g(z)\,N(ds,dz)
       -t\int_0^{\bar\lambda}(e^{ig(z)}-1)\,dz\right\}
\]
is a complex-valued local martingale. Its modulus is bounded on
$[0,T]$ by a deterministic constant, so it is a martingale.
For $0\le s\le t\le T$, division by $Z_s$ yields
\begin{align*}
 &\mathbb E\left[\exp\left\{i\theta(W_t-W_s)
    +i\int_{(s,t]\times(0,\bar\lambda]}g(z)\,N(dr,dz)\right\}
       \,\middle|\,\widehat{\mathcal F}_s\right]\\
 &\qquad=\exp\left\{-\tfrac12\theta^2(t-s)
      +(t-s)\int_0^{\bar\lambda}(e^{ig(z)}-1)\,dz\right\}.
\end{align*}
The conditional characteristic function is deterministic and
factorizes into those of a Brownian increment and a Poisson
random measure increment. Taking simple functions $g$ and
iterating over disjoint time intervals identifies the joint law
and proves that the future increments of $(W,N)$ are independent
of $\widehat{\mathcal F}_s$. In particular, $N$ is a Poisson
random measure independent of $W$. Since the atoms of $N^{(1)}$
lie below the intensity threshold and those of $N^{(2)}$ lie
above it,~\eqref{eq:poisson-embedding} follows.
\end{proof}

\subsection{Uniqueness theorem}

\begin{theorem}[Uniqueness for the nonlinear SPDE]
\label{thm:uniqueness-36}
Let $\Gamma_0\in\mathcal P_3(\mathsf E)$ have second marginal $G$.
Under Assumptions~\ref{as.scalingdefaultvolfunc},
\ref{ass:effective-Lipschitz}, and \ref{ass:drift-one-sided}
 on $E$, and $I=[0,1-\epsilon]$ with $\epsilon>0$.
\begin{enumerate}
\item[\rm (i)] \textbf{Uniqueness conditional on the common drivers.}
Two adapted $\mathcal P_3(\mathsf E)$-valued solutions
$\Gamma^1,\Gamma^2$ of~\eqref{U.5} on the same filtered probability
space, with the same initial joint distribution and the same
Brownian motion $W$ and finite simple counting process $J$,
are indistinguishable:
\begin{equation}
 \mathbb P(\Gamma_t^1=\Gamma_t^2
                   \text{ for every }t\in[0,T])=1.
 \label{U.8}
\end{equation}

\item[\rm (ii)] \textbf{Pathwise uniqueness.}
If two compatible solutions use the same drivers $(W,N)$ and
the same initial joint distribution, and their counts are given
by~\eqref{U.7}, then
\begin{equation}
 \mathbb P\bigl((\Gamma_t^1,J_t^1)=(\Gamma_t^2,J_t^2)
                    \text{ for every }t\in[0,T]\bigr)=1.
 \label{U.9}
\end{equation}

\item[\rm (iii)] \textbf{Uniqueness in law.}
Any two weak measure-valued solutions in the sense of
Definition~\ref{def:mv-solution} with the same initial 
distribution have the same   law. In particular, the law of
\[
 (\Gamma,W,J)\quad\text{on}\quad
 D([0,T];\mathcal P_3(\mathsf E))
       \times C([0,T];\mathbb R)\times D([0,T];\mathbb N_0)
\]
is uniquely determined by $\Gamma_0$. The law of $(\mu,W,J)$
is therefore also unique.

\item[\rm (iv)] \textbf{Strong representation.}
If a weak measure-valued solution exists, there is a compatible
strong solution of~\eqref{U.5}--\eqref{U.7}, unique up to
indistinguishability for the same drivers. Every compatible
solution is a measurable functional of the drivers $(W,N)$,
with a nonanticipative version in the sense of compatibility.
\end{enumerate}
\end{theorem}

\begin{proof}
Boundedness and Lipschitz continuity of $\sigma_1$ give $ 0\le\Lambda(m)\le\kappa M^a=\bar\lambda $
and, by coupling the value distributions,
\begin{equation}
 \begin{aligned}
 |\Lambda(m)-\Lambda(n)|
 &\le 2\kappa aM^{a-1}L\,W_3(m,n),\\
 W_3((\pi_x)_\#\gamma,(\pi_x)_\#\eta)
 &\le W_3(\gamma,\eta).
 \end{aligned}
 \label{U.11}
\end{equation}
In particular, a count with this intensity has finitely many
jumps on $[0,T]$.
For fixed common drivers $(W,J)$, set
\begin{equation}
 c_t(u):=(1-u)^{J_t},\qquad
 \nu_t:=\Theta_{c_t^{-1}}\Gamma_t.
 \label{U.13}
\end{equation}
Here $c_t^{-1}(u)=1/c_t(u)$ and
$\epsilon^{J_t}\le c_t(u)\le1$.
At each jump, $\Gamma_t=\mathcal T_\#\Gamma_{t-}$, so the
jumps of $\nu$ cancel. Each fixed rescaling is continuous on
$\mathcal P_3(\mathsf E)$, and $\nu$ has continuous paths in
that space. Between jumps, apply~\eqref{U.5} to
$\psi(x/c_t(u),u)$ to obtain
\begin{equation}
 \begin{aligned}
 \langle\nu_t,\psi\rangle-\langle\Gamma_0,\psi\rangle
 ={}&\sigma_0\int_0^t
\langle\nu_s,x\partial_x\psi\rangle\,dW_s +\int_0^t\langle\nu_s,A_s(x,u,\nu_s)\partial_x\psi\rangle\,ds\\
 &+\tfrac12\int_0^t\left\langle\nu_s,
      (\sigma_0^2x^2+\beta_s^2(x,u,\nu_s))
                                   \partial_{xx}\psi\right\rangle ds,
 \end{aligned}
 \label{U.17}
\end{equation}
where
\begin{eqnarray}
 A_s(x,u,\nu)
 :=c_{s-}(u)^{-1}\widehat b(c_{s-}(u)x,m_{c_{s-}}(\nu))
 =x b(c_{s-}(u)x,m_{c_{s-}}(\nu))
 \label{U.18-drift}\\
 \beta_s(x,u,\nu)
 :=c_{s-}(u)^{-1}\widehat\sigma(c_{s-}(u)x,m_{c_{s-}}(\nu))
 =x\sigma_1(c_{s-}(u)x,m_{c_{s-}}(\nu)).
 \label{U.18}
\end{eqnarray}
Only the countably many deterministic rescalings
$u\mapsto(1-u)^j$ are used. The extension of the test class
described above and their predictable versions justify this
calculation simultaneously on all inter-jump intervals.

For a fixed $c$ with $0<\underline c:=\min_Ic\le c\le1$,
write $A^c,\beta^c$ for these coefficients and
$w_c=W_3(m_c(\nu),m_c(\eta))$.
The following estimates compare points with the \emph{same}
exposure $u$:
\begin{equation}
 |\beta^c(x,u,\nu)-\beta^c(y,u,\eta)|
 \le L_*\bigl(|x-y|+\underline c^{-1}w_c\bigr),
 \label{U.19}
\end{equation}
\begin{equation}
 |\beta^c(x,u,\nu)|\le M|x|.
 \label{U.20}
\end{equation}
If $\langle\nu,|x|^3\rangle^{1/3}\le R$, then
$\|m_c(\nu)\|_3\le R$, and the drift assumptions give
\begin{equation}
 (x-y)\bigl(A^c(x,u,\nu)-A^c(y,u,\nu)\bigr)
 \le K_R|x-y|^2,
 \label{U.20-drift-state}
\end{equation}
\begin{eqnarray}
 |A^c(x,u,\nu)-A^c(x,u,\eta)|\le L_b|x|w_c,
 \label{U.20-drift-law}\\
 |A^c(x,u,\nu)|\le\|b\|_\infty|x|.
 \label{U.20-drift-growth}
\end{eqnarray}
Unlike scalar rescaling, \eqref{U.19} need not have a constant
uniform in the jump count; we therefore localize that count.

\emph{Uniqueness for the transformed equation.}
Let us show that for two solutions $\nu^1,\nu^2$ with the same $(W,J,\Gamma_0)$, 
\begin{equation}
 \nu^1=\nu^2\quad\text{a.s. on }[0,T].
 \label{U.21}
\end{equation}
Put $m_3(\nu)=\langle\nu,|x|^3\rangle$. For integers
$n>2m_3(\Gamma_0)$, set
\begin{equation}
 \begin{aligned}
 \rho_n&:=\inf\{t:m_3(\nu_t^1)+m_3(\nu_t^2)\ge n
                              \text{ or }J_t\ge n\}\wedge T,\qquad
 \bar\nu_t^i&:=\nu_{t\wedge\rho_n}^i.
 \end{aligned}
 \label{U.22}
\end{equation}
Let $\mathbb C=(\mathcal C_t)$ be the common filtration generated
by $(W,J,\nu^1,\nu^2)$, with the usual augmentation.
Its terminal sigma-field is countably generated before completion,
and $W$ remains Brownian. With $I_t=\mathbf1_{\{t\le\rho_n\}}$,
the stopped scalar coefficients are
\begin{equation}
 \begin{aligned}
 b_t^i(x,u)&=I_t A_t(x,u,\bar\nu_t^i),&
 \gamma_t(x)&=I_t\sigma_0x,\\
 \beta_t^i(x,u)&=I_t\beta_t(x,u,\bar\nu_t^i),&
 a_t^i(x,u)&=I_t\bigl(\sigma_0^2x^2+
                              \beta_t^2(x,u,\bar\nu_t^i)\bigr).
 \end{aligned}
 \label{U.24}
\end{equation}
Thus
\begin{equation}
 a_t^i(x,u)-\gamma_t(x)^2=(\beta_t^i(x,u))^2\ge0.
 \label{U.25}
\end{equation}
For the joint state $(x,u)$ the drift is $(b_t^i,0)$ and the
covariance is $\operatorname{diag}(a_t^i,0)$; the exposure
coordinate has neither drift nor diffusion.
The moment bound $m_3(\bar\nu_t^i)\le n$ gives
\begin{equation}
 \mathbb E\int_0^T\int_{\mathsf E}
       \bigl(|b_t^i(x,u)|^{3/2}+|a_t^i(x,u)|^{3/2}\bigr)
                  \bar\nu_t^i(dx,du)\,dt<\infty.
 \label{U.26}
\end{equation}
Conditional superposition
\cite[Theorem~1.3]{LackerShkolnikovZhang2023} therefore applies
with $p=3/2$ to this two-dimensional, possibly degenerate equation.
One may adjoin an unused independent common Brownian coordinate
to match the dimensions in that theorem; its coefficient is zero.

For each frozen $\bar\nu^i$, the SDE
\begin{equation}
 dY_t=b_t^i(Y_t,U)\,dt+\gamma_t(Y_t)\,dW_t
                         +\beta_t^i(Y_t,U)\,dB_t,\qquad dU_t=0,
 \label{eq.5.10}
\end{equation}
has a unique strong solution. Indeed, $U$ is a fixed parameter,
the drift is locally Lipschitz in $x$, and the diffusion is
globally Lipschitz in $x$, with linear growth for both
coefficients. These bounds are uniform in $u$ after the indicated
stopping. Standard stopped It\^o and BDG estimates give
nonexplosion and $\mathbb E\sup_{t\le T}|Y_t|^3<\infty$.
For $E=[0,\infty)$, extend the value coefficients through $x^+$;
their vanishing at zero and uniqueness preserve nonnegativity.
Coefficients can be extended constantly beyond the endpoints of
$I$, since $U$ never moves.

Superposition and uniqueness for the frozen SDE identify its
conditional marginals, as in
\cite[Section~1.6]{LackerShkolnikovZhang2023}. Hence, on one
product extension, construct both strong solutions using the
same initial pair $(Y_0,U)\sim\Gamma_0$ and the same Brownian
motion $B$, with the pair, $B$, and $\mathcal C_T$ independent:
\begin{equation}
 dY_t^i=b_t^i(Y_t^i,U)\,dt+\gamma_t(Y_t^i)\,dW_t
                    +\beta_t^i(Y_t^i,U)\,dB_t,\qquad
 Y_0^1=Y_0^2=Y_0.
 \label{U.27}
\end{equation}
They satisfy
\begin{equation}
 \mathcal L((Y_t^i,U)\mid\mathcal C_t)
 =\mathcal L((Y_t^i,U)\mid\mathcal C_T)=\bar\nu_t^i.
 \label{eq.5.11}
\end{equation}
If $E=\mathbb R$, the nonnegative square root supplied by
superposition is converted to $\beta^i$ by a predictable sign
change of its Brownian motion. The compatibility property
preserves the stated independence. The unused common Brownian
coordinate does not enter the unique strong solution and can
be discarded. Let
\[
\Delta_t=Y_t^1-Y_t^2,\qquad  w_t:=W_3(m_{c_{t-}}(\bar\nu_t^1),
                         m_{c_{t-}}(\bar\nu_t^2)),\qquad
 Q_t:=\mathbb E[|\Delta_t|^3\mid\mathcal C_t].
\]
The conditional coupling in~\eqref{eq.5.11} has the same $U$
in both coordinates, so \eqref{U.1} gives $w_t^3\le Q_t$.
Write $F_t=b_t^1(Y_t^1,U)-b_t^2(Y_t^2,U)$ and
$H_t=\beta_t^1(Y_t^1,U)-\beta_t^2(Y_t^2,U)$.
Since $c_{t-}(u)\ge\epsilon^n$ for $t\le\rho_n$,
\[
 |H_t|^2\le C_n(|\Delta_t|^2+w_t^2).
\]
The drift bound is
\begin{equation}
 |\Delta_t|\Delta_t F_t
 \le K_{n^{1/3}}|\Delta_t|^3
                    +L_b|\Delta_t|^2|Y_t^2|w_t.
 \label{U.drift-coupling}
\end{equation}
It\^o's formula for $|\Delta|^3$, with localization justified
by the third-power supremum estimates, gives
\begin{equation}
 \begin{aligned}
 \mathbb E|\Delta_t|^3\le{}&
 C_n\int_0^t\mathbb E|\Delta_s|^3\,ds
 +3L_b\int_0^t
            \mathbb E[|\Delta_s|^2|Y_s^2|w_s]\,ds\\
 &+C_n\int_0^t\mathbb E[|\Delta_s|w_s^2]\,ds.
 \end{aligned}
 \label{U.drift-Ito}
\end{equation}
Conditional H\"older and~\eqref{eq.5.11} imply
\begin{equation}
 \mathbb E[|\Delta_s|^2|Y_s^2|w_s\mid\mathcal C_s]
 \le w_sQ_s^{2/3}m_3(\bar\nu_s^2)^{1/3}
 \le n^{1/3}Q_s,
 \label{U.drift-Holder}
\end{equation}
and $\mathbb E[|\Delta_s|w_s^2\mid\mathcal C_s]\le Q_s$.
Gr\"onwall's inequality and $\Delta_0=0$ therefore give
\begin{equation}
 \bar\nu_t^1=\bar\nu_t^2
                  \quad\text{a.s. for every }t\in[0,T].
 \label{U.41}
\end{equation}
Continuity makes the equality simultaneous in $t$.
The continuous $\mathcal P_3$ paths have bounded third moments
on $[0,T]$ and $J_T<\infty$, so $\rho_n=T$ eventually, almost
surely. This proves~\eqref{U.21}; applying $\Theta_{c_t}$
proves~{\rm (i)}.
The same localized estimates apply after a common stopping time,
with a common random initial joint law: sample one shared
initial pair from that conditional law.

\emph{Pathwise uniqueness and uniqueness in law.}
For~{\rm (ii)}, enumerate the events of $N$ as
\begin{equation}
 (T_1,Z_1),\ldots,(T_K,Z_K),\qquad T_1<\cdots<T_K.
 \label{U.43}
\end{equation}
Applying~{\rm (i)} with no jumps before the first atom gives
\begin{equation}
 \Gamma_t^1=\Gamma_t^2,\qquad 0\le t<T_1.
 \label{U.44}
\end{equation}
Therefore $\mu_{T_1-}^1=\mu_{T_1-}^2$, so
\begin{equation}
 \Delta J_{T_1}^1
 =\mathbf1_{\{Z_1\le\Lambda(\mu_{T_1-}^1)\}}
 =\mathbf1_{\{Z_1\le\Lambda(\mu_{T_1-}^2)\}}
 =\Delta J_{T_1}^2.
 \label{U.45}
\end{equation}
Both joint distributions are unchanged or both are pushed
forward by $\mathcal T$. Restart~{\rm (i)} after this atom and
iterate. This proves~{\rm (ii)}, including the case $K=0$.

\emph{Uniqueness in law in the full weak solution class.}
Let $(\Gamma,W,J)$ be any weak measure-valued solution in the
sense of Definition~\ref{def:mv-solution}. Its predictable
intensity $\lambda_t=\Lambda((\pi_x)_\#\Gamma_{t-})$ is bounded
by $\bar\lambda$. By Lemma~\ref{lem:compatible-poisson-representation},
on an extension it admits representation~\eqref{U.7} with a
Poisson random measure $N$ independent of $W$. Moreover, the
future increments of $(W,N)$ are independent of the extended
filtration at each time, so this is a compatible solution.
Apply \cite[Theorem~1.5 and Lemma~2.10]{Kurtz2014} with input
$(W,N)$ and output $(\Gamma,J)$. The path spaces for the input
and output are standard Borel spaces, the input law is fixed,
and the solution constraints are compatible. Weak existence and
pathwise uniqueness~{\rm (ii)} imply joint uniqueness in law of
$(\Gamma,J,W,N)$. Projecting onto $(\Gamma,W,J)$ proves~{\rm (iii)}
for all weak solutions, without an additional compatibility
assumption in Definition~\ref{def:mv-solution}.
The same theorem gives a measurable map $\Phi_{\Gamma_0}$ such
that $(\Gamma,J)=\Phi_{\Gamma_0}(W,N)$ almost surely, with a
nonanticipative version relative to the input filtration. This
proves~{\rm (iv)} whenever weak existence holds.
\end{proof}

\subsection{Conditional McKean--Vlasov representation}

The joint SPDE is the stochastic Fokker--Planck equation of a
representative firm with a given exposure parameter.
\begin{proposition}[Conditional McKean--Vlasov representation and moment estimates]
\label{prop:cmv-representation}
Under Assumption~\ref{as.scalingdefaultvolfunc}, let $(\Gamma,W,J)$
be a weak measure-valued solution in the sense of
Definition~\ref{def:mv-solution} on a common filtration
$\mathbb C=(\mathcal C_t)$, with deterministic initial joint
distribution $\Gamma_0\in\mathcal P_3(\mathsf E)$.
There exists a constant $C_T<\infty$, depending only on $T$,
$\|b\|_\infty$, $\|\sigma_1\|_\infty$ and $\sigma_0$, such that
\begin{equation}
 \mathbb E\left[\sup_{0\le t\le T}\int_{\mathsf E}
      (1-u)^{-3J_t}|x|^3\,\Gamma_t(dx,du)\right]
 \le C_T\bigl(1+\langle\Gamma_0,|x|^3\rangle\bigr).
 \label{eq:cmv-transformed-moment}
\end{equation}
On an extension, there are a Brownian motion $B$, an initial pair
$(X_0,U)\sim\Gamma_0$, and an adapted c\`adl\`ag process $X$,
such that $(X_0,U)$, $B$ and $\mathcal C_T$ are mutually independent
and
\begin{equation}
 \begin{aligned}
 X_t={}&X_0+\int_0^t
             X_{s-}b(X_{s-},\mu_{s-})\,ds
       +\sigma_0\int_0^t X_{s-}\,dW_s
       +\int_0^t X_{s-}\sigma_1(X_{s-},\mu_{s-})\,dB_s
       -\int_0^t U X_{s-}\,dJ_s.
 \end{aligned}
 \label{eq.McKeanVlasov}
\end{equation}
 $U$  has law $G$, and
\begin{equation}
 \begin{aligned}
 \Gamma_t&=\mathcal L((X_t,U)\mid\mathcal C_t)
          =\mathcal L((X_t,U)\mid\mathcal C_T),\\
 \mu_t&=\mathcal L(X_t\mid\mathcal C_t),\qquad 0\le t\le T.
 \end{aligned}
 \label{eq.conditionalMV}
\end{equation}
Moreover, the representative process satisfies
\begin{equation}
 \mathbb E\left[\sup_{0\le t\le T}|X_t|^3\right]
 \le C_T\bigl(1+\langle\Gamma_0,|x|^3\rangle\bigr).
 \label{eq:cmv-maximal-moment}
\end{equation}
In particular, for $\Gamma_0=\mu_0\otimes G$, $X_0$ and $U$
are independent, but $X_t$ and $U$ need not remain conditionally
independent after defaults. The corresponding system is
\begin{equation}
 \left\{
 \begin{aligned}
 dX_t={}&X_{t-}b(X_{t-},\mu_{t-})\,dt
       +\sigma_0X_{t-}\,dW_t
       +X_{t-}\sigma_1(X_{t-},\mu_{t-})\,dB_t
       -U X_{t-}\,dJ_t,\\
 \Gamma_t={}&\mathcal L((X_t,U)\mid\mathcal C_t),
       \qquad \mu_t=(\pi_x)_\#\Gamma_t,\\
 \lambda_t={}&\Lambda(\mu_{t-})
       =\kappa\,\mathbb E[
            \sigma_1^a(X_{t-},\mu_{t-})\mid\mathcal C_{t-}].
 \end{aligned}
 \right.
 \label{eq.stochasticFP}
\end{equation}
\end{proposition}

\begin{proof}
Use $c_t(u)=(1-u)^{J_t}$ and
$\nu_t=\Theta_{c_t^{-1}}\Gamma_t$.
The jump-removal calculation uses only the weak equation and
the finiteness of $J_T$, and gives
\begin{equation}
 \begin{aligned}
 \langle\nu_t,\psi\rangle-\langle\Gamma_0,\psi\rangle
 ={}&\int_0^t\langle\nu_s,A_s\partial_x\psi\rangle\,ds
       +\sigma_0\int_0^t
\langle\nu_s,x\partial_x\psi\rangle\,dW_s
+\tfrac12\int_0^t
       \langle\nu_s,(\sigma_0^2x^2+\beta_s^2)
                \partial_{xx}\psi\rangle\,ds,
 \end{aligned}
 \label{R.11}
\end{equation}
with continuous $\mathcal P_3(\mathsf E)$ paths and coefficients
\begin{equation}
 A_s(x,u)=x b(c_{s-}(u)x,\mu_{s-}),\qquad
 \beta_s(x,u)=x\sigma_1(c_{s-}(u)x,\mu_{s-}).
 \label{R.12-drift}
\end{equation}
\emph{A priori moment estimate.}
Write $a_s(x,u)=\sigma_0^2x^2+\beta_s^2(x,u)$. The transformed
coefficients have uniform linear-growth bounds
\[
 |A_s(x,u)|\le\|b\|_\infty|x|,\qquad
 0\le a_s(x,u)\le(\sigma_0^2+\|\sigma_1\|_\infty^2)x^2,
\]
independent of the number of defaults and of $u$.
For $V(x)=(1+x^2)^{3/2}$, we have
$|xV'(x)|\le3V(x)$ and $x^2|V''(x)|\le6V(x)$.
Define $\mathcal A_s f=A_sf'+\tfrac12 a_sf''$ for functions
of $x$. The growth bounds imply $\mathcal A_sV\le CV$, with
$C$ depending only on the coefficient bounds.
For $R>0$, let
\[
 g_R(v)=R(1-e^{-v/R}),\qquad V_R(x)=g_R(V(x)).
\]
Then $V_R\in C_b^3(\mathbb R)$ and $V_R\uparrow V$ as
$R\to\infty$. Since $g_R$ is increasing and concave and
$v g_R'(v)\le g_R(v)$ for $v\ge0$, the chain rule gives
\[
 \mathcal A_sV_R=g_R'(V)\mathcal A_sV
             +\tfrac12 a_sg_R''(V)(V')^2
       \le Cg_R'(V)V\le CV_R.
\]
Using $V_R$ as a test in~\eqref{R.11} yields
\begin{align*}
 \langle\nu_t,V_R\rangle
 ={}&\langle\Gamma_0,V_R\rangle
    +\int_0^t\langle\nu_s,\mathcal A_sV_R\rangle\,ds\\
 &+\sigma_0\int_0^t\langle\nu_s,xV_R'(x)\rangle\,dW_s.
\end{align*}
For fixed $R$, the drift integrand is bounded (both
$xV_R'$ and $x^2V_R''$ are bounded), and
$|xV_R'(x)|\le3Vg_R'(V)\le3R$ makes the stochastic integral a
square-integrable martingale. Taking expectations and applying
Gr\"onwall's inequality gives
\[
 \mathbb E\langle\nu_t,V_R\rangle
       \le e^{Ct}\langle\Gamma_0,V_R\rangle.
\]
Monotone convergence, together with $V(x)\asymp 1+|x|^3$,
implies
\begin{equation}
 \sup_{0\le t\le T}\mathbb E\langle\nu_t,|x|^3\rangle
       \le C_T\bigl(1+\langle\Gamma_0,|x|^3\rangle\bigr).
 \label{eq:cmv-third-moment}
\end{equation}
In particular, the time integral of the transformed third
moment is integrable, without any additional assumption on $J$
or on moments of the original solution.

\emph{Conditional superposition.}
The common diffusion for the joint state is $(\sigma_0x,0)$
and the residual covariance is $\operatorname{diag}(\beta_s^2,0)$.
By the growth bounds and~\eqref{eq:cmv-third-moment},
\begin{equation}
 \begin{aligned}
 &\mathbb E\int_0^T\int_{\mathsf E}
               (|A_s|^{3/2}+|a_s|^{3/2})\,d\nu_s\,ds\\
 &\qquad\le C\mathbb E\int_0^T
                  (1+\langle\nu_s,|x|^3\rangle)\,ds<\infty.
 \end{aligned}
 \label{R.drift-integrability}
\end{equation}
This verifies the integrability hypothesis of
\cite[Theorem~1.3]{LackerShkolnikovZhang2023} with $p=3/2$.

To apply that theorem on a countably generated terminal
sigma-field, use the raw natural filtration
$\mathcal C_t^0=\sigma(\Gamma_s,W_s,J_s:0\le s\le t)$.
Its terminal sigma-field is countably generated, since the
processes have paths in Polish path spaces. The transformed
coefficients are progressive in this filtration, $W$ remains
Brownian, and~\eqref{R.11} continues to hold there. Adjoin an
unused independent common Brownian coordinate to match the
dimensions of the superposition theorem, as in the proof of
Theorem~\ref{thm:uniqueness-36}. On $E=[0,\infty)$ extend the
value coefficients through $x^+$ and extend the exposure argument
constantly beyond the endpoints of $I$. The zero drift and
diffusion of the exposure coordinate preserve $U\in I$.

Conditional superposition gives a continuous pair $(Y,U)$ with
$U$ constant, an idiosyncratic Brownian motion, and conditional
marginals $\nu_t$ given the common filtration and its terminal
sigma-field. Its compatibility property ensures that the
idiosyncratic Brownian motion remains Brownian after adjoining
the common terminal sigma-field and the initial pair. Since
$\Gamma_0$ is deterministic, the initial pair, the idiosyncratic
Brownian motion and the common terminal sigma-field are mutually
independent. If $E=\mathbb R$, a predictable sign change of the
first idiosyncratic Brownian coordinate (taking the sign to be
$1$ at zero) converts the nonnegative square root to $\beta_s$;
the Brownian property in this enlarged filtration preserves
independence.

With the measure and count processes fixed as random coefficients,
$A_s,\beta_s$ are locally Lipschitz in $x$, uniformly in $s,u$ on
bounded sets, with linear growth. Hence the frozen SDE has a unique
strong solution; the unused common Brownian coordinate does not
enter this solution and may be discarded. On a product extension
of the original space, take $(Y_0,U)\sim\Gamma_0$ and a Brownian
motion $B$, independent of one another and of $\mathcal C_T$,
and solve
\begin{equation}
 dY_t=A_t(Y_t,U)\,dt+\sigma_0Y_t\,dW_t+\beta_t(Y_t,U)\,dB_t,
 \qquad dU_t=0.
 \label{eq:cmv-frozen-sde}
\end{equation}
For $E=[0,\infty)$, vanishing of the value coefficients at zero
and pathwise uniqueness preserve nonnegativity. The localized strong-solution construction uses only the natural
common paths, the initial pair and the idiosyncratic Brownian
motion. Applying this construction on the superposition extension
with its initial pair and Brownian motion gives the superposition
solution by pathwise uniqueness. The inputs have the same joint
law on both extensions, so the joint laws of the resulting
solutions and the natural common paths coincide. In particular,
$\mathcal L((Y_t,U)\mid\mathcal C_T^0)=\nu_t$.
Since the strong solution is measurable with respect to the
natural common paths and the independent initial pair and
Brownian motion, conditioning on the original $\mathcal C_T$
gives the same conditional marginals. Thus, by the tower
property and adaptedness of $\nu$,
\[
 \mathcal L((Y_t,U)\mid\mathcal C_T)
       =\mathcal L((Y_t,U)\mid\mathcal C_t)=\nu_t.
\]
This argument does not require countable generation of the
original common filtration.

\emph{Maximal moment estimate and reconstruction.}
The uniform linear-growth bounds in~\eqref{eq:cmv-frozen-sde}
and the standard stopped It\^o, Burkholder--Davis--Gundy and
Gr\"onwall estimates yield
\[
 \mathbb E\sup_{0\le t\le T}|Y_t|^3
       \le C_T\bigl(1+\langle\Gamma_0,|x|^3\rangle\bigr).
\]
The constant is independent of $J$, $\kappa$, $\epsilon$ and $G$.
Taking conditional expectations given $\mathcal C_T$, first at
rational times (and $T$) and then using continuity in
$\mathcal P_3(\mathsf E)$, yields
\[
 \sup_{0\le t\le T}\langle\nu_t,|x|^3\rangle
 \le\mathbb E\left[\sup_{0\le s\le T}|Y_s|^3
                         \mid\mathcal C_T\right].
\]
Taking expectations and using
$\langle\nu_t,|x|^3\rangle=\int_{\mathsf E}
 (1-u)^{-3J_t}|x|^3\,\Gamma_t(dx,du)$ proves
\eqref{eq:cmv-transformed-moment}.

Set $X_t=c_t(U)Y_t$. Since
$dc_t(U)=-Uc_{t-}(U)\,dJ_t$ and $Y$ is continuous,
integration by parts gives~\eqref{eq.McKeanVlasov}.
Taking conditional joint laws gives
$\mathcal L((X_t,U)\mid\mathcal C_T)
 =\mathcal L((X_t,U)\mid\mathcal C_t)
 =\Theta_{c_t}\nu_t=\Gamma_t$.
Since $0<c_t(U)\le1$, the maximal moment estimate for $Y$
implies~\eqref{eq:cmv-maximal-moment}. The conditional path kernel
and left limits give
$\mathcal L((X_{t-},U)\mid\mathcal C_{t-})=\Gamma_{t-}$,
with predictable versions. This proves~\eqref{eq.conditionalMV}
and the intensity identity in~\eqref{eq.stochasticFP}.
\end{proof}

\begin{proposition}[Conditional law of a strong solution satisfies the SPDE]
\label{prop:cmv-to-spde}
Let $\mathbb C=(\mathcal C_t)$ satisfy the usual conditions,
 $W$ be a $\mathbb C$-Brownian motion, and $J$ be a finite
simple $\mathbb C$-adapted counting process with $J_0=0$.
Let  $(X_0,U)\sim\Gamma_0$, the Brownian motion
$B$, and $\mathcal C_T$ be independent, and define
\[
 \mathcal H_t=\mathcal C_t\vee
          \sigma(X_0,U,B_s:0\le s\le t),
\]
with the usual augmentation.
Suppose that $X$ is an $\mathbb H$-adapted c\`adl\`ag strong
solution of
\begin{equation}
 \begin{aligned}
 dX_t={}&X_{t-}b(X_{t-},\mu_{t-})\,dt+\sigma_0X_{t-}\,dW_t+X_{t-}\sigma_1(X_{t-},\mu_{t-})\,dB_t
                       -U X_{t-}\,dJ_t,
 \end{aligned}
 \label{eq:strong-cmv}
\end{equation}
where the coefficients satisfy Assumption ~\ref{as.scalingdefaultvolfunc} and
\begin{equation}
 \Gamma_t=\mathcal L((X_t,U)\mid\mathcal C_t),\qquad
 \mu_t=(\pi_x)_\#\Gamma_t,
 \label{eq:conditional-law}
\end{equation}
and $\Gamma$ has an adapted c\`adl\`ag
$\mathcal P_3(\mathsf E)$-valued version.
Then, for every $t\in(0,T]$,
\begin{equation}
 \Gamma_{t-}=\mathcal L((X_{t-},U)\mid\mathcal C_{t-}),
 \qquad
 \mathcal C_{t-}:=\sigma\Bigl(\bigcup_{s<t}\mathcal C_s\Bigr).
 \label{eq:left-limit-conditional-law}
\end{equation}
For every $\psi\in\mathcal D_3$, almost surely for all $t$,
\begin{equation}
 \begin{aligned}
 \langle\Gamma_t,\psi\rangle-\langle\Gamma_0,\psi\rangle
 ={}&\int_0^t
\langle\Gamma_{s-},\psi\circ\mathcal T-\psi\rangle\,dJ_s\\
 &+\sigma_0\int_0^t
\langle\Gamma_{s-},x\partial_x\psi\rangle\,dW_s
       +\int_0^t\langle\Gamma_s,\mathcal L_{\mu_s}^x\psi\rangle\,ds.
 \end{aligned}
 \label{eq:spde-from-strong}
\end{equation}
Here $\mathcal L_\mu^x$ is the operator in
Theorem~\ref{thm.scalingdefaultrisk}.
Thus $\Gamma$ satisfies~\eqref{eq.heterogeneous.markedlimit}, so $\mu$ satisfies~\eqref{eq.scalingdefaultlimit}.
If $J$ has $\mathbb C$-predictable intensity $\Lambda(\mu_{t-})$,
then $(\Gamma,W,J)$ is a weak measure-valued solution in the
sense of Definition~\ref{def:mv-solution}.
\end{proposition}

\begin{proof}
Independence preserves the Brownian properties of $W,B$ in
$\mathbb H$ and of $B$ after adjoining $\mathcal C_T$, and gives
\begin{equation}
 \mathbb E[Z\mid\mathcal C_t]=\mathbb E[Z\mid\mathcal C_s],
 \qquad Z\in L^1(\mathcal H_s),\quad s\le t\le T,
 \label{eq:compatibility}
\end{equation}
Thus $\Gamma_t=\mathcal L((X_t,U)\mid\mathcal C_T)$.
The conditional path law has weakly c\`adl\`ag marginals by bounded
convergence; agreement with $\Gamma$ at rational times and $T$
identifies all marginals and left limits. Hence, at every
$\mathbb C$-stopping time $\rho\le T$,
\begin{equation}
 \mathcal L((X_{\rho-},U)\mid\mathcal C_T)
 =\Gamma_{\rho-}
 =\mathcal L((X_{\rho-},U)\mid\mathcal C_{\rho-})
 \quad\text{on }\{\rho>0\},
 \label{eq:left-limit-at-jump}
\end{equation}
The last equality uses that $\Gamma_{\rho-}$ is
$\mathcal C_{\rho-}$-measurable. Taking $\rho=t$
proves~\eqref{eq:left-limit-conditional-law}.

Localize at $\tau_n:=\inf\{t:J_t+
\int_0^t(1+\langle\mu_s,|x|^3\rangle)\,ds\ge n\}\wedge T$,
with $\inf\varnothing=\infty$. Set
$H_s=X_{s-}\partial_x\psi(X_{s-},U)$,
$V_s=\sigma_1(X_{s-},\mu_{s-})H_s$, and
$F=\psi\circ\mathcal T-\psi$. It\^o's formula reads
\begin{equation}
 d\psi(X_t,U)=\mathcal L_{\mu_t}^x\psi(X_t,U)\,dt
       +\sigma_0H_t\,dW_t+V_t\,dB_t+F(X_{t-},U)\,dJ_t.
 \label{eq:ito-cmv}
\end{equation}
For $I_s=\mathbf1_{\{s\le\tau_n\}}$, the Brownian integrands are
square integrable and the drift is integrable. The identities in
\cite[Proposition~1.2 and Appendix~B, Lemma~B.1]{LackerShkolnikovZhang2023}
apply by independence and~\eqref{eq:compatibility}, with predictable versions:
\begin{align}
 \mathbb E\!\left[\int_0^t I_sV_s\,dB_s
                     \,\middle|\,\mathcal C_t\right]&=0,
 \label{eq:B-projection}\\
 \mathbb E\!\left[\int_0^t I_sH_s\,dW_s
                     \,\middle|\,\mathcal C_t\right]
 &=\int_0^t I_s\mathbb E[H_s\mid\mathcal C_s]\,dW_s
 =\int_0^t I_s\langle\Gamma_{s-},x\partial_x\psi\rangle\,dW_s.
 \label{eq:common-bm-projected}
\end{align}
Conditioning the finite stopped jump sum first on $\mathcal C_T$,
using~\eqref{eq:left-limit-at-jump}, and then on $\mathcal C_t$ gives
\begin{equation}
 \mathbb E\!\left[\int_0^t I_sF(X_{s-},U)\,dJ_s
                      \,\middle|\,\mathcal C_t\right]
 =\int_0^t I_s\langle\Gamma_{s-},F\rangle\,dJ_s.
 \label{eq:jump-projection}
\end{equation}
Conditional Fubini treats the drift, and the path kernel identifies
the stopped conditional law as $\Gamma_{t\wedge\tau_n}$.
Thus conditioning~\eqref{eq:ito-cmv} proves the stopped
\eqref{eq:spde-from-strong}. Since $J_T<\infty$ and $\Gamma$
has c\`adl\`ag $\mathcal P_3$ paths, $\tau_n=T$ eventually almost
surely. Removing localization proves the claim, including the
intensity assertion.
\end{proof}

\subsection{Application to Theorem~\ref{thm.scalingdefaultrisk}}

In the critical regime, Theorem~\ref{thm.scalingdefaultrisk}
provides weak limits $(\Gamma,W,J)$ with
$\Gamma_0=\mu_0\otimes G$ satisfying
\eqref{eq.intensity} and~\eqref{eq.heterogeneous.markedlimit}.
They are weak measure-valued solutions in the sense of
Definition~\ref{def:mv-solution}. Under the additional
Assumptions~\ref{ass:effective-Lipschitz} and
\ref{ass:drift-one-sided}, Theorem~\ref{thm:uniqueness-36}(iii)
makes their joint law unique in the entire weak solution class. Tightness and identification therefore imply
convergence of the full sequence
\[
 (\Gamma^N,W^N,J^N)\ \Longrightarrow\ (\Gamma,W,J)
 \quad\text{in}\quad
 D([0,T];\mathcal P_3(\mathsf E)\times\mathbb R\times\mathbb R).
\]
$(\mu^N,W^N,J^N)$ thus converges by projection. The jump map is
$\Gamma_t=\mathcal T_\#\Gamma_{t-}$, and the marginal jump term
is $\int_{\mathsf E}[\varphi((1-u)x)-\varphi(x)]\,
\Gamma_{t-}(dx,du)$; it cannot generally be replaced by
averaging $u$ independently against $G$.

In the vanishing-default regime, $\kappa=0$ and $J=0$.
The same uniqueness result gives convergence of the full
sequence. Since the initial law is $\mu_0\otimes G$ and the
continuous coefficients do not depend on $u$, the joint law
remains $\Gamma_t=\mu_t\otimes G$, with $\mu$ solving
\eqref{eq.scalingdefaultsubcritlim}.

Proposition~\ref{prop:cmv-representation} applies directly to
every such weak limit, since $\Gamma_0=\mu_0\otimes G$ belongs
to $\mathcal P_3(\mathsf E)$. The transformed third-moment bound
\eqref{eq:cmv-transformed-moment} follows from the limiting SPDE
itself and requires no extra integrability condition or
fourth-moment estimate inherited from the particle system.

In the systemic-collapse regime $\kappa_N\to+\infty$,
Proposition~\ref{pr.divergingcollapse} instead gives the
positive-time limit $\Gamma_t=\delta_0\otimes G$.
No finite value of $\kappa$ in~\eqref{eq.kappa} represents this
regime, and, unless $\mu_0=\delta_0$, its positive-time limit
does not extend to a right-continuous path with initial law
$\mu_0\otimes G$. Finally, if $G=\delta_\alpha$, the marked
equation and both representation results reduce to the
homogeneous-exposure formulas with multiplier $1-\alpha$.

%% file: Examples.tex
\section{Examples}
\label{sec.examples}

We work in the critical regime on $E=[0,\infty)$, with $\kappa>0$,
$\mu_0\in\mathcal P_3(E)$ and $\mu_0((0,\infty))=1$.
The examples illustrate feedback in default arrivals, an exact reduction
of nonlinear growth, and the role of heterogeneous default exposures.
The benchmark and the first two subsections have homogeneous exposures
$G=\delta_\alpha$, with $q=1-\alpha\in(0,1)$; write
$\Theta_r\mu=(x\mapsto rx)_\#\mu$ for $r>0$.

\begin{remark}[Constant coefficients]
For $b(x,\mu)=b$ and $\sigma_1(x,\mu)=\sigma_1>0$, the value of a
representative firm  has the representation
\[
 X_t=X_0\ q^{J_t}\exp\left\{
 \left(b-\frac{\sigma_0^2+\sigma_1^2}{2}\right)t
       +\sigma_0W_t+\sigma_1B_t\right\}
\]
where $X_0\sim\mu_0$, $J$ is a Poisson process with rate $\lambda=\kappa\sigma_1^a$ and $B$, $W$ and $J$ are independent. For $t>0$,
conditional on the common history, $\mu_t$ is a mixture of lognormal laws
(a single lognormal law if $\mu_0$ is a point mass).
This benchmark separates proportional stochastic growth from common
default losses; its default intensity is constant.
\end{remark}

\subsection{Self-exciting defaults and collective fragility}
\label{subsec:self-exciting-defaults}

This example makes volatility depend on both individual firm value
and collective financial fragility. For $\ell,s,\eta>0$ and
$b_0\in\mathbb R$, set
\begin{equation}
 \begin{aligned}
 h(x)&=\frac{\ell}{\ell+x},\qquad
 F(\mu)=\int_E h(x)\,\mu(dx),\\
 b(x,\mu)&=b_0,\qquad
 \sigma_1(x,\mu)=s+\eta F(\mu)h(x).
 \end{aligned}
 \label{eq:self-exciting-coefficients}
\end{equation}
Both $h(x)$ and $F(\mu)$ increase when firm values fall. The default
intensity is
\begin{equation}
 \lambda_t=\Lambda(\mu_{t-}),\qquad
 \Lambda(\mu)=\kappa\int_E
       \bigl(s+\eta F(\mu)h(x)\bigr)^a\,\mu(dx).
 \label{eq:self-exciting-intensity}
\end{equation}

\begin{proposition}[Increase of the default intensity after a default]
\label{prop:self-exciting-defaults}
The coefficients~\eqref{eq:self-exciting-coefficients} satisfy
Assumptions~\ref{as.scalingdefaultvolfunc},
\ref{ass:effective-Lipschitz} and \ref{ass:drift-one-sided}. Moreover,
\begin{align}
 \kappa s^a\le\Lambda(\mu)&\le\kappa(s+\eta)^a,
       &&\mu\in\mathcal P_3(E),
 \label{eq:self-exciting-intensity-bounds}\\
 \Lambda(\Theta_q\mu)&>\Lambda(\mu),
       &&\mu((0,\infty))>0.
 \label{eq:self-exciting-intensity-increase}
\end{align}
Thus each default strictly increases the post-default rate, while
the default process is nonexplosive.
\end{proposition}

\begin{proof}
The function $h$ is $\ell^{-1}$-Lipschitz, so
$|F(\mu)-F(\nu)|\le\ell^{-1}W_3(\mu,\nu)$.
Since $xh(x)$ is bounded by $\ell$ and is $1$-Lipschitz,
\[
 |x\sigma_1(x,\mu)-y\sigma_1(y,\nu)|
 \le(s+\eta)|x-y|+\eta W_3(\mu,\nu).
\]
These estimates, boundedness of $\sigma_1$ and the linear drift
verify the coefficient assumptions and the intensity bounds.
Also, $h(qx)\ge h(x)$, strictly for $x>0$, so
$F(\Theta_q\mu)>F(\mu)$ whenever $\mu((0,\infty))>0$.
Substitution in~\eqref{eq:self-exciting-intensity} proves the strict
increase. The jump rule in~\eqref{eq.scalingdefaultlimit} is
$\mu_\tau=\Theta_q\mu_{\tau-}$; bounded intensity gives nonexplosion.
\end{proof}

\begin{figure}[htbp]
 \centering
 \begin{subfigure}[t]{0.45\textwidth}
  \centering
  \includegraphics[width=\linewidth]{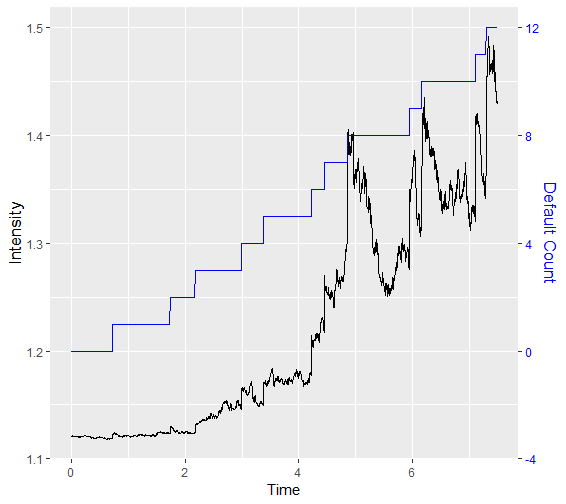}
  \caption{Default intensity and count, $b_0=1.1$.}
 \end{subfigure}\hfill
 \begin{subfigure}[t]{0.55\textwidth}
  \centering
  \includegraphics[width=\linewidth]{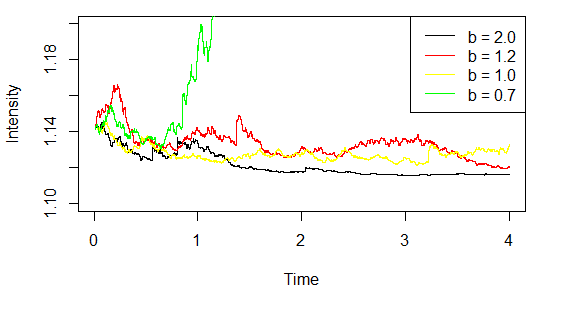}
  \caption{Default intensity for different growth rates $b_0$.}
  \label{fig:selfexcitingdiffsimul}
 \end{subfigure}
 \caption{Self-exciting defaults: $\ell=1$, $s=1$, $\eta=1.5$,
 $\alpha=0.3$, $\sigma_0=0.4$, $\kappa\approx1.12$, $a=5$.}
 \label{fig:selfexcitingheatmap}
\end{figure}

For the common history $\mathcal H_t$ generated by $(\mu,W,J)$,
at a bounded default time $\tau$ and as $h\downarrow0$,
\begin{equation}
 \mathbb P(J_{\tau+h}-J_\tau\ge1\mid\mathcal H_\tau)
 =\Lambda(\mu_\tau)h+o_{L^1}(h).
 \label{eq:self-exciting-short-time-risk}
\end{equation}
This follows from bounded intensity and right-continuity of
$t\mapsto\Lambda(\mu_t)$.
Together with the scaling limit, the example gives a micro-foundation
for self-exciting aggregate default arrivals: heavy-tailed idiosyncratic
shocks generate defaults, whose contagion losses raise financial
fragility and hence the next default rate. This connects to
Hawkes' self-exciting processes~\cite{Hawkes1971} and their use in
portfolio credit risk~\cite{EGG10}. The intensity here depends on the
evolving distribution and need not have a linear Hawkes representation.
Figure~\ref{fig:selfexcitingheatmap} illustrates excitation and the
effect of growth on recovery; persistent distress can produce clusters
of defaults, while~\eqref{eq:self-exciting-intensity-bounds} precludes
infinitely many defaults in finite time.

\subsection{An exactly reducible nonlinear growth model}
\label{subsec:nonlinear-firm-growth}

Proportional stochastic growth is a basic ingredient of models of
firm-size dynamics; see, for example, Luttmer~\cite{Luttmer2007}.
Here the growth rate responds to mean firm value. The example admits
an exact reduction and shows that controlling the mean need not
control relative dispersion. For $K,\sigma>0$ and $\delta>r>0$, set
\begin{equation}
 \begin{aligned}
 m_1(\mu)&=\int_E x\,\mu(dx),\qquad
 g(m)=r-\delta\frac{m}{K+m},\\
 b(x,\mu)&=g(m_1(\mu)),\qquad \sigma_1(x,\mu)=\sigma.
 \end{aligned}
 \label{eq:nonlinear-growth-coefficients}
\end{equation}
The growth rate decreases with the mean, representing a common
constraint on expansion. Since $g$ is bounded and Lipschitz,
$|m_1(\mu)-m_1(\nu)|\le W_3(\mu,\nu)$ and $g\le r$, the
coefficients satisfy Assumptions~\ref{as.scalingdefaultvolfunc},
\ref{ass:effective-Lipschitz} and \ref{ass:drift-one-sided}.
The default intensity is constant: $\lambda=\kappa\sigma^a$.

\begin{proposition}[Exact reduction and relative dispersion]
\label{prop:nonlinear-growth-reduction}
Set $M_0=m_1(\mu_0)>0$. Let $M$ be a solution of
\begin{equation}
 dM_t=M_{t-}g(M_{t-})\,dt+\sigma_0M_{t-}\,dW_t
                  -\alpha M_{t-}\,dJ_t.
 \label{eq:nonlinear-growth-mean}
\end{equation} where $W$ is a Brownian motion and $J$ an
independent Poisson process with intensity $\lambda$.
Let $Z_0\sim\Theta_{1/M_0}\mu_0$ independent of $(W,J)$, $B$
an independent Brownian motion  and define
\begin{equation}
 \rho_t=\mathcal L\left(Z_0e^{\sigma B_t-\sigma^2t/2}\right).
 \label{eq:nonlinear-growth-shape}
\end{equation}
Then the solution of~\eqref{eq.scalingdefaultlimit} is
\begin{equation}
 \mu_t=\Theta_{M_t}\rho_t,\qquad m_1(\mu_t)=M_t,
 \label{eq:nonlinear-growth-reconstruction}
\end{equation}
and its squared coefficient of variation satisfies
\begin{equation}
 V_t:=\frac{\langle\mu_t,x^2\rangle}{M_t^2}-1
       =e^{\sigma^2t}(1+V_0)-1.
 \label{eq:nonlinear-growth-heterogeneity}
\end{equation}
If $\sigma_0=0$, then
\begin{equation}
 0<M_t\le\max\left\{M_0,\frac{Kr}{\delta-r}\right\},\qquad t\ge0.
 \label{eq:nonlinear-growth-mean-bound}
\end{equation}
\end{proposition}

\begin{proof}
The scalar equation has a unique positive strong solution because
$m\mapsto mg(m)$ is globally Lipschitz and each jump multiplies
$M$ by $q>0$. Set $Z_t=Z_0e^{\sigma B_t-\sigma^2t/2}$ and
$X_t=M_tZ_t$. The product rule gives
\[
 dX_t=X_{t-}g(M_{t-})\,dt+\sigma_0X_{t-}\,dW_t
                  +\sigma X_{t-}\,dB_t-\alpha X_{t-}\,dJ_t.
\]
Independence and $\mathbb EZ_t=1$ identify its conditional law as
$\Theta_{M_t}\rho_t$, with mean $M_t$.
Bounded growth coefficients give finite third moments on finite
intervals, so Proposition~\ref{prop:cmv-to-spde} and
Theorem~\ref{thm:uniqueness-36} identify the unique SPDE solution.
The identity $\mathbb EZ_t^2=e^{\sigma^2t}\mathbb EZ_0^2$ proves
\eqref{eq:nonlinear-growth-heterogeneity}. If $\sigma_0=0$, between
defaults $\dot M=Mg(M)$ has positive equilibrium $Kr/(\delta-r)$;
downward jumps give~\eqref{eq:nonlinear-growth-mean-bound}.
\end{proof}

The nonlinear distributional evolution thus reduces to the scalar
process $M$ and the deterministic family $(\rho_t)$ of relative
firm-value distributions. When $\mu_0=\delta_{x_0}$, $\mu_t$ is
lognormal with log-mean $\log M_t-\sigma^2t/2$ and log-variance
$\sigma^2t$. In particular, a bounded mean when $\sigma_0=0$ can
coexist with growing relative dispersion. Common proportional
losses leave $V_t$ unchanged at default times.

A default raises the subsequent per-capita growth rate, since
$g(qm)>g(m)$, but leaves the default intensity unchanged.
Recovery in firm values therefore need not reduce the likelihood
of further systemic events. Indeed, a sufficient condition for
long-run decay of the mean is
\begin{equation}
 r-\frac{\sigma_0^2}{2}+\lambda\log q<0.
 \label{eq:nonlinear-growth-collapse-condition}
\end{equation}
Applying It\^o's formula to $\log M_t$, using $g\le r$ and the
strong laws for $W_t/t$ and $J_t/t$, gives
$\limsup_{t\to\infty}t^{-1}\log M_t
 \le r-\sigma_0^2/2+\lambda\log q$ almost surely.
Thus~\eqref{eq:nonlinear-growth-collapse-condition} implies
$M_t\to0$ almost surely. This is long-time behavior within the
critical regime, distinct from the systemic-collapse scaling regime.

\subsection{Heterogeneous exposures, mean-reversion and stationary solutions}
\label{sec.heterogeneousmeanreversion}

This example combines heterogeneous contagion losses, self-exciting
defaults and a restoring drift. It shows why the joint distribution
of firm values and exposures matters, and how a stationary regime can
coexist with endogenous default clustering.
Let $I=[0,1-\epsilon]$, $\mathsf E=E\times I$, and let
$G((0,1-\epsilon])=1$, with $\epsilon\in(0,1)$.
For example, independent fixed marks $\alpha_i\sim G$ and
$f_i(d)=\alpha_i$ for $d\ge1$, $f_i(0)=0$, satisfy
Assumption~\ref{as.scalingdefaultfgrowth}.
Take $a>4$, $\theta,c,s,\eta>0$, $\sigma_0\ge0$, and set
\begin{equation}
 \varsigma(x)=s+\eta\frac{\theta}{\theta+x},\qquad
 \sigma_1(x,\mu)=\varsigma(x),\qquad
 b(x,\mu)=\frac{\sigma_0^2+\varsigma(x)^2}{2}
                    +c\frac{\theta-x}{\theta+x}.
 \label{eq.hmr.coefficients}
\end{equation}
Write $\Gamma_t=\mathcal L((X_t,U)\mid\mathcal C_t)$ and
$\mu_t=(\pi_x)_\#\Gamma_t$, with $\Gamma_0=\mu_0\otimes G$ and
$U\sim G$ fixed. The representative-firm dynamics are
\begin{equation}
 \begin{aligned}
 dX_t&=X_{t-}b(X_{t-})\,dt+\sigma_0X_{t-}\,dW_t
       +X_{t-}\varsigma(X_{t-})\,dB_t-UX_{t-}\,dJ_t,\\
 \lambda_t&=\Lambda(\mu_{t-}),\qquad
 \Lambda(\mu)=\kappa\int_E\varsigma(x)^a\,\mu(dx).
 \end{aligned}
 \label{eq.hmr.dynamics}
\end{equation}
At a default, $\Gamma_t=\mathcal T_\#\Gamma_{t-}$, where
$\mathcal T(x,u)=((1-u)x,u)$. Firm value and exposure therefore
generally become dependent, although initially independent.

For $Y_t=\log X_t$, the chosen drift yields
\begin{equation}
 dY_t=c\frac{\theta-X_{t-}}{\theta+X_{t-}}\,dt
       +\sigma_0\,dW_t+\varsigma(X_{t-})\,dB_t
       +\log(1-U)\,dJ_t.
 \label{eq.hmr.logdynamics}
\end{equation}
Put $\ell(u)=-\log(1-u)$ and $\bar\lambda=\kappa(s+\eta)^a$.
If $c>\bar\lambda|\log\epsilon|$, the compensated logarithmic
drift is positive below, and negative above, the restoring level
\begin{equation}
 x_*(u,\lambda)=\theta\frac{c-\lambda\ell(u)}{c+\lambda\ell(u)}>0,
 \qquad 0\le\lambda\le\bar\lambda.
 \label{eq.hmr.restoringlevel}
\end{equation}
This level decreases with vulnerability and with default intensity.
\begin{proposition}[Bounded default intensity and distributional stability]
\label{pr.hmr.stability}
For~\eqref{eq.hmr.coefficients}, the following hold.
\begin{enumerate}
\item[\rm (i)] Assumptions~\ref{as.scalingdefaultvolfunc},
\ref{ass:effective-Lipschitz} and \ref{ass:drift-one-sided} hold.
The marked limiting equation has a unique  solution in
law, positive initial values remain positive, and
\begin{equation}
 \kappa s^a\le\lambda_t\le\bar\lambda=\kappa(s+\eta)^a.
 \label{eq.hmr.intensitybounds}
\end{equation}
\item[\rm (ii)] At each default time $\tau$,
\begin{equation}
 \Lambda(\mu_\tau)=\kappa\int_{\mathsf E}
       \varsigma((1-u)x)^a\,\Gamma_{\tau-}(dx,du)
       >\Lambda(\mu_{\tau-}).
 \label{eq.hmr.selfexcitation}
\end{equation}
\item[\rm (iii)] Set $\bar v=\sigma_0^2+(s+\eta)^2$ and
$V(x)=x^4+x^{-1}$, with $V(0)=+\infty$. If
\begin{equation}
 c>c_{\min}:=\max\left\{2\bar v,\,
          \frac{\bar v}{2}+\bar\lambda(\epsilon^{-1}-1)\right\},
 \qquad \langle\mu_0,V\rangle<\infty,
 \label{eq.hmr.stabilitycondition}
\end{equation}
then $\Gamma$ admits an invariant probability law $\Pi_*$ on
$\mathcal S_G=\{\gamma\in\mathcal P_3(\mathsf E):
 (\pi_u)_\#\gamma=G\}$ such that
\begin{equation}
 \int_{\mathcal S_G}\langle\gamma,V\rangle\,\Pi_*(d\gamma)<\infty.
 \label{eq.hmr.invariantlaw}
\end{equation}
In particular, $\gamma(\{0\}\times I)=0$ for $\Pi_*$-almost every
$\gamma$.
\end{enumerate}
\end{proposition}

\begin{proof}
Both coefficients are bounded and Lipschitz, $b$ is nonincreasing,
and $\varsigma\ge s>0$. The effective coefficients $xb(x)$ and
$x\varsigma(x)=sx+\eta\theta x/(\theta+x)$ are globally Lipschitz.
Interlacing the diffusion with Poisson candidates of rate
$\bar\lambda$ gives existence, and
Theorem~\ref{thm:uniqueness-36} gives uniqueness.
Multiplicative diffusion and jump factors in $[\epsilon,1)$
preserve positivity. The bounds in (i) are immediate; strict
decrease of $\varsigma$ and $U>0$ give (ii).

For (iii), let $r(x)=(\theta-x)/(\theta+x)$ and
$v(x)=\sigma_0^2+\varsigma(x)^2$. The firm-value generator satisfies
\[
 \frac{\mathcal A_{\lambda,u}x^p}{x^p}
 =pc\,r(x)+\frac{p^2}{2}v(x)+\lambda\{(1-u)^p-1\},
 \qquad p\in\{4,-1\}.
\]
Condition~\eqref{eq.hmr.stabilitycondition} makes these coefficients
uniformly negative at infinity for $p=4$ and at zero for $p=-1$.
The other power is negligible at each respective boundary, and
compact intervals contribute a bounded term. Hence
$\mathcal A_{\lambda,u}V\le C-dV$, uniformly in
$u\in I$ and $0\le\lambda\le\bar\lambda$, for some $C,d>0$.
Localized It\^o's formula for $e^{dt}V(X_t)$ and Fatou's lemma give
\begin{equation}
 \mathbb E\langle\mu_t,V\rangle
 \le e^{-dt}\langle\mu_0,V\rangle
             +\frac Cd(1-e^{-dt}),\qquad t\ge0.
 \label{eq.hmr.momentbound}
\end{equation}
In particular, for some $C_0<\infty$ and all $r,R>0$,
\begin{equation}
 \sup_{t\ge0}\mathbb E\mu_t((0,r))\le C_0r,\qquad
 \sup_{t\ge0}\mathbb E\mu_t((R,\infty))\le C_0R^{-4}.
 \label{eq.hmr.massbounds}
\end{equation}

The same construction from every initial state in $\mathcal S_G$
defines a Feller Markov process in $W_3$. Indeed, couple solutions
using the same common Brownian motion and Poisson candidates.
Diffusion estimates give continuous dependence between candidates;
the jump pushforward and $\Lambda$ are continuous in $W_3$.
An independent continuous candidate mark equals the limiting
acceptance threshold with probability zero. Induction over the
finitely many candidates gives convergence in probability at every
fixed time, and hence the Feller property.

The lower semicontinuous functional $F_V(\gamma)=\langle\gamma,V\rangle$
has compact sublevel sets in $\mathcal S_G$: the exposure coordinate
is compact and
$\int_{x>R}x^3\,\gamma(dx,du)\le F_V(\gamma)/R$.
By~\eqref{eq.hmr.momentbound}, the time-averaged laws
$\Pi_T=T^{-1}\int_0^T\mathcal L(\Gamma_t)\,dt$ are tight.
The Krylov--Bogoliubov theorem gives an invariant subsequential
limit~\cite[Theorem~3.1.1 and Corollary~3.1.2]{daprato1996}.
Lower semicontinuity and the averaged bound give
$\int F_V\,d\Pi_*\le C/d$, proving~\eqref{eq.hmr.invariantlaw}.
\end{proof}

The stationary regime is a law of the random joint distribution:
initializing $\Gamma_0\sim\Pi_*$ makes $\Gamma$, and hence $\mu$,
stationary. Uniqueness of this invariant law and convergence to it
are not asserted. The example supplies a micro-foundation for
bounded self-exciting default intensities in which recovery and
heterogeneous losses act through the firm-value distribution.

\paragraph{Numerical comparison at fixed average exposure}
Take
\begin{equation}
 a=5,\quad\kappa=32,\quad\theta=c=1,\quad
 \sigma_0=0.2,\quad s=0.3,\quad\eta=0.2,\quad\mu_0=\delta_1.
 \label{eq.hmr.numericalparameters}
\end{equation}
Compare $G=\tfrac12\delta_{\alpha_L}+\tfrac12\delta_{\alpha_H}$
with $(\alpha_L,\alpha_H)=(0.10,0.40)$ in Case A and
$(0.05,0.45)$ in Case B, taking $\epsilon=1-\alpha_H$.
Both have $\mathbb E_GU=0.25$, while B has more dispersed exposures.
In both cases $\bar v=0.29$, $0.07776\le\lambda_t\le1$, and
$\Lambda(\delta_1)=0.32768$.
For a default from the reference state $\Gamma^-=\delta_1\otimes G$,
\begin{equation}
 \mu^+=\tfrac12\delta_{1-\alpha_L}+\tfrac12\delta_{1-\alpha_H},
 \qquad
 \Lambda^+:=\Lambda(\mu^+)
   =16\sum_{u\in\{\alpha_L,\alpha_H\}}
                    \left(0.3+\frac{0.2}{2-u}\right)^5.
 \label{eq.hmr.numericaljump}
\end{equation}
\begin{center}
\begin{tabular}{c c c c c}
\hline
Case & $(\alpha_L,\alpha_H)$ & $c_{\min}$ & $\Lambda^+$
     & $\operatorname{Var}_{\mu^+}(X)$\\
\hline
A & $(0.10,0.40)$ & $0.81167$ & $0.396759$ & $0.0225$\\
B & $(0.05,0.45)$ & $0.96318$ & $0.401738$ & $0.0400$\\
\hline
\end{tabular}
\end{center}
The post-default mean is $0.75$ in both cases, but the intensity
increases by approximately $21.08\%$ in A and $22.60\%$ in B.
Here $u\mapsto\varsigma(1-u)^a$ is strictly convex, so the mean-preserving
spread of exposures in B increases the post-default rate. Thus equal
aggregate mean losses can have different implications for subsequent
default risk. These are exact comparisons at the specified reference
state; the distribution generally evolves before the first default.
Both cases satisfy~\eqref{eq.hmr.stabilitycondition}, so they admit
the stationary regimes described above despite the self-excitation.


%% file: ScalingLimit.bbl
\newcommand{\etalchar}[1]{$^{#1}$}
\providecommand{\bysame}{\leavevmode\hbox to3em{\hrulefill}\thinspace}
\providecommand{\MR}{\relax\ifhmode\unskip\space\fi MR }
\providecommand{\MRhref}[2]{%
  \href{http://www.ams.org/mathscinet-getitem?mr=#1}{#2}
}
\providecommand{\href}[2]{#2}

%% file: AppendixA.tex
Throughout this appendix,  we work under Assumptions~\ref{as.scalingdefaultcommnoise}-
\ref{as.scalingdefaultreplace}.  $\kappa_N$ is defined in \eqref{as.scalingdefaultscale}.

The filtration $\mathbb F^{k,N}$ includes all the fixed functions
$(f_i)_{i\ge1}$. Write $K_N:=\lfloor T/\Delta_N\rfloor$ and
$I=[0,1-\epsilon]$.
\begin{lemma}
\label{le.scalingdefaultmomentbound}
For every $0<T<\infty$ and every sequence $\Delta_N\to0$,
there exists $C_T<\infty$ such that
\begin{equation}
 \sup_{N\ge1}\sup_{1\le i\le N}
 \mathbb E\!\left[\max_{0\le k\le K_N}|X_k^{i,N}|^4\right]\le C_T.
 \label{eq.scalingdefault25}
\end{equation}
In particular, 
the stopped empirical distributions satisfy
\[
 \sup_{N,i}\mathbb E\!\left[
       \max_{k\le K_N}A_k^N|X_k^{i,N}|^4\right]\le C_T,
 \qquad
 \sup_N\mathbb E\!\left[
       \sup_{t\le T}\langle\hat\mu_t^{N},|x|^4\rangle\right]\le C_T.
\]
More generally, for every bounded Borel function $h:I\to\mathbb R$,
\[
 \sup_N\mathbb E\!\left[
       \sup_{t\le T}
       \langle\hat\Gamma_t^N,|h(u)|\,|x|^4\rangle\right]
 \le C_T\|h\|_\infty.
\]
\end{lemma}

\begin{proof}
The maximal-product argument in \eqref{eq.divergingcollapse.productmaximal} uses only $\Delta_N\to0$,
the coefficient and moment bounds, and $0\le f_i(d)\le1-\epsilon$.
Apply the same decomposition according to the last replacement,
without the exposure indicator. Conditioning at each starting
index $\ell$, then using independence of replacements and
\eqref{eq.divergingcollapse.defaultbound}, yields
\[
 \mathbb E\max_{k\le K_N}|X_k^{i,N}|^4
 \le C_T(1+K_Np_N^*)\le C_T,
\]
since
\[
 K_Np_N^*
 \le T\frac{p_N^*}{\Delta_N}
 \sim T\Delta_N^{a/2-1}L(\Delta_N^{-1/2})
 \longrightarrow0
\]
by regular variation and $a>4$.
This proves the uniform maximal moment estimate for any
sequence $\Delta_N\to0$, without any restriction on
$\kappa_N$.\end{proof}

\begin{lemma}
\label{le.scalingdefaultcrossterm}
If $\sup_N\kappa_N<\infty$ then for each $p\in[0,4]$, there is
$C_{p,T}<\infty$, independent of $N,i,k$, such that
\[
 \mathbb E\!\left[A_k^N|X_k^{i,N}|^pD_k^N\right]
 \le C_{p,T}\Delta_N,
 \qquad k\Delta_N\le T,\quad 1\le i\le N.
\]
For every bounded Borel function $h:I\to\mathbb R$, one also has
\[
 \mathbb E\!\left[
    A_k^N|h(\alpha_i)|\,|X_k^{i,N}|^pD_k^N\right]
 \le C_{p,T}\|h\|_\infty\Delta_N.
\]
\end{lemma}

\begin{proof}
It suffices to prove the unweighted estimate. The case $k=0$ is
immediate since $D_0^N=0$. For $k\ge1$, put
\[
 \mathcal H_{k-1}^N
 :=\mathbb F^{k-1,N}\vee\sigma(\epsilon_{k-1}^{0,N}),
 \qquad
 B_j:=\mathbf1_{\{R_{k-1}^{j,N}\le0\}}.
\]
By Lemma~\ref{le.scalingdefaultproborder},
\[
 \mathbb E[B_j\mid\mathcal H_{k-1}^N]\le C\Delta_N/N,
 \qquad
 \mathbb E[D_k^N\mid\mathcal H_{k-1}^N]\le C\Delta_N.
\]
This proves the case $p=0$.
For $p\in(0,4]$, the coefficient and innovation bounds give
$\mathbb E[(R_{k-1}^{i,N})_+^p\mid\mathcal H_{k-1}^N]\le C_p$,
where $r_+:=\max\{r,0\}$. The update rule and
$A_k^ND_k^N\le1$ imply
\[
 A_k^N|X_k^{i,N}|^pD_k^N
 \le A_{k-1}^N|X_{k-1}^{i,N}|^p
          (R_{k-1}^{i,N})_+^p\sum_{j\ne i}B_j
       +|\eta_k^{i,N}|^p B_i.
\]
Conditional on $\mathcal H_{k-1}^N$, all exposures   and
previous states are fixed, and the new idiosyncratic shocks
are independent. Thus $(R_{k-1}^{i,N})_+^p$ is independent of
$(B_j)_{j\ne i}$ under this conditioning. The replacement
$\eta_k^{i,N}$ is independent of these returns and of
$\mathcal H_{k-1}^N$. Consequently,
\[
 \mathbb E[A_k^N|X_k^{i,N}|^pD_k^N\mid\mathcal H_{k-1}^N]
 \le C_p\Delta_N A_{k-1}^N|X_{k-1}^{i,N}|^p
        +C_p\Delta_N/N.
\]
Take expectations and apply
Lemma~\ref{le.scalingdefaultmomentbound}, using $|x|^p\le1+|x|^4$.
The weighted estimate follows from $|h(\alpha_i)|\le\|h\|_\infty$.
\end{proof}

%% file: AppendixB.tex
\label{app.scalingdefaulttight}
Throughout this appendix, we work under
Assumptions~\ref{as.scalingdefaultcommnoise}--
\ref{as.scalingdefaultreplace}, with $\Delta_N\to0$ and
\[
 \sup_N\kappa_N<\infty,
\]
where $\kappa_N$ is defined in~\eqref{as.scalingdefaultscale}.
Fix $T>0$.
Recall that
$I=[0,1-\epsilon]$, $\mathsf E=[0,\infty)\times I$, and
$\mathcal P_3(\mathsf E)$ carries the $3$-Wasserstein metric
associated with the Euclidean metric on $\mathsf E$.
The filtration $\mathbb F^{k,N}$ includes all the fixed functions
$(f_i)_{i\ge1}$.

We prove tightness of the joint empirical distributions of firm
value and exposure, together with the common noise and default count.
Recall
\[
 A_k^N:=\mathbf1_{\{D_j^N\le1,\ 0\le j\le k\}},\qquad
 \hat J_t^N:=\sum_{(k+1)\Delta_N\le t}A_k^ND_k^N.
\]
For $k=\lfloor t/\Delta_N\rfloor$, define the shifted variables
\begin{align*}
 Z_k^{i,N}:=(1-f_i(D_k^N))X_k^{i,N},\qquad
 \hat\Gamma_t^{Z,N}:=\frac1N\sum_{i=1}^N
       \delta_{(A_k^NZ_k^{i,N},\alpha_i)},\qquad
 \hat I_t^N :=\sum_{j\Delta_N\le t}A_j^ND_j^N.
\end{align*}
The unshifted joint empirical distribution and its value marginal are
\[
 \hat\Gamma_t^N:=\frac1N\sum_{i=1}^N
       \delta_{(A_k^NX_k^{i,N},\alpha_i)},\qquad
 \hat\mu_t^{N}:=(\pi_x)_\#\hat\Gamma_t^N.
\]
Likewise, $\hat\mu_t^{Z,N}:=(\pi_x)_\#\hat\Gamma_t^{Z,N}$.
The marks are retained under replacement and stopping.
Since $\epsilon X_k^{i,N}\le Z_k^{i,N}\le X_k^{i,N}$, the
moment bounds of Appendix~A apply to both joint distributions.
Also,
$\hat I_{k\Delta_N}^N-\hat J_{k\Delta_N}^N=A_k^ND_k^N$.
In the original variables, the loss caused by the defaults counted in $D^N_k$ is applied one step later and is therefore predictable. The variables $Z^{i,N}_k$ apply it at the step at which the defaults are counted, so that all jumps of the shifted process are triggered by new defaults, whose conditional probability is $O(\Delta_N)$. The one-step conditional estimates then follow directly.

We use the test functions
\[
 \mathcal D:=\operatorname{span}
 \{\varphi(x)h(u):\varphi\in C_b^2(\mathbb R),\ h\in C(I)\}.
\]
Each $\psi\in\mathcal D$ and its first two derivatives in $x$ are
bounded; no derivative in $u$ is required.

\begin{lemma}
\label{le.shiftedprojtightness} For every $\psi\in\mathcal D$ and
$c_1,c_2\in\mathbb R$, the sequence
\[
 Y_t^N:=\langle\hat\Gamma_t^{Z,N},\psi\rangle
                  +c_1\hat I_t^N+c_2W_t^N,\qquad 0\le t\le T,
\]
is tight in $D([0,T],\mathbb R)$.
\end{lemma}

\begin{proof}
Write $\delta=\Delta_N$, $K=\lfloor T/\delta\rfloor$,
$Y_k=Y_{k\delta}^N$, and
$M_{2,k}=\langle\hat\mu_{k\delta}^{N},x^2\rangle$.
Set
\[
 \bar Y_{k+1}:=\frac1N\sum_i
     \psi(A_k^NX_{k+1}^{i,N},\alpha_i)
     +c_1\hat I_{k\delta}^N+c_2W_{(k+1)\delta}^N.
\]
Since $A^N_{k+1} = A^N_k$ unless $D^N_{k+1} \geq 2,$ and $\hat{I}^N$
increases only at defaults, $Y_{k+1}=\overline{Y}_{k+1}$  on $
\{D^N_{k+1} = 0\}$. Hence
\begin{equation}
 |Y_{k+1}-\bar Y_{k+1}|
 \le(2\|\psi\|_\infty+|c_1|)
                 A_k^N\mathbf1_{\{D_{k+1}^N>0\}}.
 \label{eq.tightness1}
\end{equation}
Its conditional first absolute and second moments are $O(\delta)$
by Lemma~\ref{le.scalingdefaultproborder}.
Replacing $X_{k+1}^{i,N}$ in $\bar Y_{k+1}$ by
\[
 \widetilde X_{k+1}^{i,N}
 =Z_k^{i,N}+X_k^{i,N}\bigl(b_{k,i}^N\delta+
     \sqrt\delta(\sigma_0\epsilon_k^{0,N}
                         +v_{k,i}^N\epsilon_k^{i,N})\bigr),
\]
where $b_{k,i}^N=b(X_k^{i,N},\mu_{k\delta}^{N})$ and
$v_{k,i}^N=\sigma_1(X_k^{i,N},\mu_{k\delta}^{N})$,
costs at most $2\|\psi\|_\infty A_k^ND_{k+1}^N/N$;
its conditional first absolute and second moments are $O(\delta/N)$.
Taylor expansion and conditional centering of the fresh noise terms
bound the conditional drift, while Jensen's inequality and bounded
$\partial_x\psi$ bound the second moment. Together with
\eqref{eq.tightness1}, these give
\begin{equation}
 \left|\mathbb E[Y_{k+1}-Y_k\mid\mathbb F^{k,N}]\right|
 +\mathbb E[(Y_{k+1}-Y_k)^2\mid\mathbb F^{k,N}]
 \le C\delta(1+M_{2,k}),\qquad k<K.
 \label{eq.tightness2}
\end{equation}

Stop at $\nu_R=\inf\{k\le K:M_{2,k}>R\}\wedge K$,
with $\inf\varnothing=\infty$, and put $Y_k^R=Y_{k\wedge\nu_R}$.
The drift and conditional variance bounds in~\eqref{eq.tightness2}
give, for stopping indices $L_N\le U_N\le K$ with
$(U_N-L_N)\delta\le\theta+\delta$,
\begin{equation}
 \mathbb E|Y_{U_N}^R-Y_{L_N}^R|^2
 \le C_R\bigl((\theta+\delta)+(\theta+\delta)^2\bigr).
 \label{eq.tightnesscond}
\end{equation}
Lemma~\ref{le.scalingdefaultproborder} and Doob's inequality give
$\sup_N\mathbb E[\hat I_T^N+\sup_{t\le T}|W_t^N|^2]\le C_T$,
hence compact containment for $Y^N$ and its stopped versions.
Thus~\eqref{eq.tightnesscond} verifies Aldous's tightness criterion
\cite{Aldous1978} for the stopped processes.
Finally, Jensen's inequality and
Lemma~\ref{le.scalingdefaultmomentbound} yield
\[
 \sup_N\mathbb P\!\left(\max_{k\le K}M_{2,k}>R\right)
 \le R^{-2}\sup_N\mathbb E\!\left[
       \sup_{t\le T}\langle\hat\mu_t^{N},x^4\rangle\right]
 \le C_T/R^2.
\]
Letting $R\to\infty$ removes the stopping and proves tightness.
\end{proof}
The next lemma transfers tightness and weak limits from the
shifted processes to the original ones.

\begin{lemma}
\label{le.shifteddistance} Let
$\mathcal S=\mathcal P_3(\mathsf E)\times\mathbb R\times\mathbb R$.
Let $d_{\mathcal S}$ be the usual Skorokhod $J_1$ metric on
$D([0,T],\mathcal S)$, defined using the uniform time-change
error and the product metric
$\mathcal W_3(\nu,\nu')+|w-w'|+|j-j'|$ on $\mathcal S$. Then
\[
 d_{\mathcal S}\!\left(
    (\hat\Gamma^{Z,N},W^N,\hat I^N),
    (\hat\Gamma^N,W^N,\hat J^N)\right)
 \xrightarrow[N\to\infty]{\mathbb P}0.
\]
\end{lemma}

\begin{proof}
Write $\delta=\Delta_N$ and $K=\lfloor T/\delta\rfloor$.
For $N$ sufficiently large that $K\ge4$, define
\[
 \lambda_N(t)=
 \begin{cases}
  2t,&0\le t\le\delta,\\
  t+\delta,&\delta\le t\le(K-2)\delta,\\
  (K-1)\delta+
     \displaystyle\frac{T-(K-1)\delta}{T-(K-2)\delta}
                     \bigl(t-(K-2)\delta\bigr),
       &(K-2)\delta\le t\le T.
 \end{cases}
\]
This is a strictly increasing continuous bijection of $[0,T]$,
whether or not $T$ is a grid point, and
$0\le\lambda_N(t)-t\le\delta$.
Coupling atoms with the same firm label leaves the exposure
coordinate unchanged and gives, for $k,\ell\le K$,
\begin{equation}
 \mathcal W_3\!\left(
     \hat\Gamma_{k\delta}^{Z,N},\hat\Gamma_{\ell\delta}^N
                  \right)^3
 \le \frac1N\sum_{i=1}^N
          |A_k^NZ_k^{i,N}-A_\ell^NX_\ell^{i,N}|^3.
 \label{eq.scalingdefaulttight2}
\end{equation}
Exclude multiple defaults and defaults in the last three grid
indices by setting
\[
 \mathcal B_N:=
   \bigcup_{k=0}^K\{D_k^N\ge2\}
       \ \cup\ \bigcup_{j=K-2}^K\{D_j^N>0\}.
\]
Lemma~\ref{le.scalingdefaultproborder} and its conditional
one-step bound imply
\begin{equation}
 \mathbb P(\mathcal B_N)\le C_T\delta.
 \label{eq.scalingdefaulttight3}
\end{equation}
On $\mathcal B_N^c$, all $A_k^N=1$. If
$k=\lfloor t/\delta\rfloor$ and
$\ell=\lfloor\lambda_N(t)/\delta\rfloor$, then
$\ell\in\{k,k+1\}$. When $\ell=k+1$,
$\hat I_t^N=\hat J_{\lambda_N(t)}^N$ and the right-hand side
of~\eqref{eq.scalingdefaulttight2} is a one-step value increment.
When $\ell=k$, the time is in an initial or terminal interval:
either $k=0$ or $k\ge K-2$. In either case $D_k^N=0$ on
$\mathcal B_N^c$, so both the empirical distributions and the
counts agree at these indices.
Let
\[
 U_N:=\sum_{k=0}^{K-1}\frac1N\sum_{i=1}^N
                     A_k^N|Z_k^{i,N}-X_{k+1}^{i,N}|^3.
\]
On survival, $X_{k+1}^{i,N}-Z_k^{i,N}$ is just the drift and
noise increment displayed in the previous proof. On default,
$X_{k+1}^{i,N}=\eta_{k+1}^{i,N}$ and $|Z_k^{i,N}|\le|X_k^{i,N}|$.
The third-moment bounds on the noise terms, independence of
replacements, and Lemma~\ref{le.scalingdefaultproborder} therefore
give
\[
 \mathbb E\!\left[
    A_k^N|Z_k^{i,N}-X_{k+1}^{i,N}|^3
        \,\middle|\,\mathbb F^{k,N}\right]
 \le C A_k^N\left(
       \delta^{3/2}|X_k^{i,N}|^3
       +\frac{\delta}{N}(1+|X_k^{i,N}|^3)\right).
\]
Summing and applying Lemma~\ref{le.scalingdefaultmomentbound},
\begin{equation}
 \mathbb E[U_N]\le C_T(\sqrt\delta+N^{-1})
       \longrightarrow0,
 \qquad U_N\xrightarrow[N\to\infty]{\mathbb P}0.
 \label{eq.scalingdefaulttight4}
\end{equation}
If $B_0$ bounds the common noise terms, the indices $k,\ell$
differ by at most one, so
$|W_t^N-W_{\lambda_N(t)}^N|\le B_0\sqrt\delta$.
Consequently, on $\mathcal B_N^c$,
\[
 \sup_{t\le T}\left[
    \mathcal W_3(\hat\Gamma_t^{Z,N},
                         \hat\Gamma_{\lambda_N(t)}^N)^3
    +|\hat I_t^N-\hat J_{\lambda_N(t)}^N|
    +|W_t^N-W_{\lambda_N(t)}^N|\right]
 \le U_N+B_0\sqrt\delta.
\]
Equations~\eqref{eq.scalingdefaulttight3}--%
\eqref{eq.scalingdefaulttight4} and
$\|\lambda_N-\operatorname{id}\|_\infty\le\delta$ prove the
claimed Skorokhod convergence.
\end{proof}

\begin{theorem}
\label{thm.scalingdefaulttight} Both sequences
\[
 \bigl\{(\hat\Gamma^{Z,N},W^N,\hat I^N):N\ge1\bigr\},
 \qquad
 \bigl\{(\hat\Gamma^N,W^N,\hat J^N):N\ge1\bigr\}
\]
are tight in
$D([0,T],\mathcal P_3(\mathsf E)\times\mathbb R\times\mathbb R)$.
Their value-marginal triples
$(\hat\mu^{Z,N},W^N,\hat I^N)$ and
$(\hat\mu^{N},W^N,\hat J^N)$ are consequently tight in
$D([0,T],\mathcal P_3(\mathbb R)\times\mathbb R\times\mathbb R)$.
\end{theorem}

\begin{proof}
We apply Jakubowski's criterion
\cite[Theorem~3.1]{jakubowski1986skorokhod} on
$\mathcal S=\mathcal P_3(\mathsf E)\times\mathbb R^2$.
Since $0\le Z_k^{i,N}\le X_k^{i,N}$, Lemmas
\ref{le.scalingdefaultmomentbound} and
\ref{le.scalingdefaultproborder}, together with Doob's inequality, give
\[
 \sup_N\mathbb E\!\left[
   \sup_{t\le T}\langle\hat\Gamma_t^{Z,N},x^4\rangle
   +\hat I_T^N+\sup_{t\le T}|W_t^N|^2\right]\le C_T.
\]
The closed sets
\[
 \mathcal K_R=\{(\nu,w,j)\in\mathcal S:
    \langle\nu,x^4\rangle\le R,\ |w|\le R,\ 0\le j\le R\}
\]
are compact: $I$ is compact, and the fourth-moment bound gives
tightness and uniform integrability of third moments, hence compactness
in $\mathcal P_3(\mathsf E)$. Markov's inequality therefore establishes
compact containment. The continuous family
\[
 \mathcal Q=\{(\nu,w,j)\mapsto\langle\nu,\psi\rangle+c_1j+c_2w:
       \psi\in\mathcal D,\ c_1,c_2\in\mathbb R\}
\]
separates points and is closed under addition. Its scalar projections
are tight by Lemma~\ref{le.shiftedprojtightness}, so Jakubowski's
criterion proves tightness of the shifted triples.
Lemma~\ref{le.shifteddistance} transfers this to the unshifted triples.
The value-marginal assertion follows
because $\nu\mapsto(\pi_x)_\#\nu$ is $1$-Lipschitz for $\mathcal W_3$.
\end{proof}

%% file: AppendixC.tex

\subsection{Proof of Lemma \ref{le.scalingdefaultsecmomentcont}}

\begin{proof}
Let $\gamma_n\to\gamma$ in $\mathcal P_3(\mathsf E)$ and put
$m_n=(\pi_x)_\#\gamma_n$, $m=(\pi_x)_\#\gamma$.
Projection is $1$-Lipschitz for $\mathcal W_3$, so $m_n\to m$,
and the third moments of $\gamma_n$ and $\gamma$ are uniformly
bounded by some $R<\infty$.
Choose a continuous cutoff $0\le\chi_L\le1$ equal to one on $[0,L]$
and zero outside $[0,2L]$. Joint continuity of $H$ and compactness
of $[0,2L]\times I\times(\{m_n:n\ge1\}\cup\{m\})$ imply uniform convergence
$H(\cdot,\cdot,m_n)\to H(\cdot,\cdot,m)$ there.
Weak convergence of $\gamma_n$ therefore gives
\[
 \int\chi_L(x)H(x,u,m_n)\,\gamma_n(dx,du)
 \longrightarrow
 \int\chi_L(x)H(x,u,m)\,\gamma(dx,du).
\]
For $L\ge1$, the growth bound controls each omitted tail by
$CR(L^{-1}+L^{-3})$. Letting $n\to\infty$ and then
$L\to\infty$ proves continuity of $F_H$.

For the path-space assertion, choose common time changes
$\lambda_n$ such that
\begin{equation}
 \sup_{t\le T}\left(
   |\lambda_n(t)-t|+
   \mathcal W_3(\gamma_t^n,\gamma_{\lambda_n(t)})+
   |a_t^n-a_{\lambda_n(t)}|\right)\longrightarrow0.
 \label{eq.scalingdeafult2}
\end{equation}
The range of the c\`adl\`ag path $\gamma$ has compact closure.
Continuity of each $F_{H_j}$ consequently gives
\begin{equation}
 \max_{1\le j\le m}\sup_{t\le T}
   |F_{H_j}(\gamma_t^n)-F_{H_j}(\gamma_{\lambda_n(t)})|
   \longrightarrow0.
 \label{eq.funcjointconv}
\end{equation}
Together with~\eqref{eq.scalingdeafult2}, this proves the joint
convergence using the same time changes for every coordinate.
\end{proof}

\subsection{Proof of Proposition \ref{prop.scalingdefault}}
\label{proof.scalingdefault}

\begin{proof}
Let $T>0$ and suppose that $\Delta_N\to0$ and
$\sup_N\kappa_N<\infty$, where $\kappa_N$ is defined
in~\eqref{as.scalingdefaultscale}.
Let $\psi(x,u)=\phi(x)h(u)$ be a tensor test function
with $\phi\in C_b^3(\mathbb R)$ and $h\in C(I)$. We use the stopped processes of Section~\ref{sec.scalingproof}, and write
$\delta=\Delta_N$, $K=\lfloor T/\delta\rfloor$,
$\hat\mu^{N}=(\pi_x)_\#\hat\Gamma^N$. Set
\[
 y_{k,i}=A_k^NX_k^{i,N},\quad d_k=A_k^ND_k^N\in\{0,1\},\quad
 q_{k,i}=1-\alpha_i d_k,\quad
 \Sigma_t(g)=\sum_{(k+1)\delta\le t}\frac1N\sum_i g_{k,i},
\]
\[
b_{k,i}=b(y_{k,i},\hat\mu_{k\delta}^{N}),\quad{} v_{k,i}=\sigma_1(y_{k,i},\hat\mu_{k\delta}^{N}),\quad
 r_{k,i}=b_{k,i}\delta+
\sqrt\delta(\sigma_0\epsilon_k^{0,N}+v_{k,i}\epsilon_k^{i,N}).
\]
The filtration $\mathbb F^{k,N}$ includes all fixed exposure functions;
the coefficients are measurable with respect to it, whereas the current
noise terms are independent of it. By Assumption~\ref{as.scalingdefaultfgrowth},
$q_{k,i}y_{k,i}+y_{k,i}r_{k,i}$ is the pre-replacement value
multiplied by $A_k^N$.

For $\gamma\in\mathcal P_3(\mathsf E)$ and $m=(\pi_x)_\#\gamma$, put
\[
 \mathcal T(x,u)=((1-u)x,u),\quad
 F_\psi(\gamma)=\langle\gamma,\psi\circ\mathcal T-\psi\rangle,\quad
 B_\psi(\gamma)=\langle\gamma,x\partial_x\psi\rangle,\quad
 D_\psi(\gamma)=\langle\gamma,\mathcal L_m^x\psi\rangle.
\]
We estimate the residual
\begin{align*}
 \xi_t^\psi(\gamma,w,j)
 &:=\langle\gamma_t,\psi\rangle-\langle\gamma_0,\psi\rangle
       -\int_0^tF_\psi(\gamma_{s-})\,dj_s-\int_0^tD_\psi(\gamma_s)\,ds
       -\sigma_0\int_0^tB_\psi(\gamma_{s-})\,dw_s.
\end{align*}
Telescoping the empirical increments and expanding at $q_{k,i}y_{k,i}$ gives
\begin{equation}
 \langle\hat\Gamma_t^N,\psi\rangle-\langle\hat\Gamma_0^N,\psi\rangle
 =H_t^N+B_t^N+C_t^N+M_t^N+Q_t^N+E_t^N,
 \label{eq.scalingdefault12}
\end{equation}
where, with the arguments $(q_{k,i}y_{k,i},\alpha_i)$ understood
in the derivatives,
\begin{align}
 H_t^N&=\Sigma_t\bigl(\psi(q_{k,i}y_{k,i},\alpha_i)
                              -\psi(y_{k,i},\alpha_i)\bigr),
 \label{eq.scalingdefault27}\\
 B_t^N&=\delta\Sigma_t(y_{k,i}\partial_x\psi\,b_{k,i}),
 \label{eq.scalingdefault28}\\
 C_t^N&=\sigma_0\sqrt\delta\,\Sigma_t
                   (y_{k,i}\partial_x\psi\,\epsilon_k^{0,N}),
 \label{eq.scalingdefault29}\\
 M_t^N&=\sqrt\delta\,\Sigma_t
                   (y_{k,i}\partial_x\psi\,v_{k,i}\epsilon_k^{i,N}),
 \label{eq.scalingdefault30}\\
 Q_t^N&=\tfrac12\Sigma_t(y_{k,i}^2\partial_{xx}\psi\,r_{k,i}^2).
 \label{eq.scalingdefault26}
\end{align}
The error $E^N$ comprises stopping, replacement and Taylor remainders.
The first two are bounded in supremum norm by
\[
 2\|\psi\|_\infty\left(
 \mathbf1_{\{A_K^N=0\}}+\frac1N\sum_{k<K}A_k^ND_{k+1}^N\right),
\]
whose expectation is $O(\delta+N^{-1})$ by
Lemma~\ref{le.scalingdefaultproborder}.
Since $\mathbb E[|r_{k,i}|^3\mid\mathbb F^{k,N}]\le C\delta^{3/2}$,
Lemma~\ref{le.scalingdefaultmomentbound} bounds the Taylor remainder by
$C\delta^{3/2}\sum_{k<K}N^{-1}\sum_i\mathbb E|y_{k,i}|^3
\le C_T\sqrt\delta$. Hence
\begin{equation}
 \mathbb E\sup_{t\le T}|E_t^N|
       \le C_T(\sqrt\delta+N^{-1}).
 \label{eq.scalingdefault11}
\end{equation}

Because $d_k\in\{0,1\}$ and
$\hat J_t^N=\sum_{(k+1)\delta\le t}d_k$, the jump term is exactly
\begin{equation}
 H_t^N=\int_0^t
   \langle\hat\Gamma_{s-}^N,\psi\circ\mathcal T-\psi\rangle\,d\hat J_s^N.
 \label{eq.scalingdefault6}
\end{equation}
At $(k+1)\delta$ the integrand uses $\hat\Gamma_{k\delta}^N$,
as required by the one-step delay of $\hat J^N$.

For $j=1,2$, the mean value theorem gives
\[
 |\partial_x^j\psi(q_{k,i}y_{k,i},\alpha_i)
       -\partial_x^j\psi(y_{k,i},\alpha_i)|\le C|y_{k,i}|d_k.
\]
Conditioning on $\mathbb F^{k,N}$ to average the current noise terms
and applying Lemma~\ref{le.scalingdefaultcrossterm} bounds the errors
from removing $q_{k,i}$ in $B^N,C^N,Q^N$ by
$O(\delta),O(\sqrt\delta),O(\delta)$, respectively, in expected
supremum norm. After this replacement, $B^N$ and $C^N$ are the
first-order drift and common-noise integrals in $\xi^\psi$, up to
an $O(\delta)$ terminal drift interval.
Conditional independence of the idiosyncratic noise terms and
Doob's inequality give
\begin{equation}
 \mathbb E\sup_{t\le T}|M_t^N|^2
 \le\frac{C\delta}{N^2}\sum_{k<K}\sum_i\mathbb E|y_{k,i}|^2
 \le\frac{C_T}{N}.
 \label{eq.scalingdefault9}
\end{equation}

In $Q^N$, the terms in $r_{k,i}^2$ involving $b_{k,i}\delta$
have expected supremum norm $O(\sqrt\delta)$. For the remaining
centered quadratic term, put
\[
 c_{k,i}=\tfrac12y_{k,i}^2\partial_{xx}\psi(y_{k,i},\alpha_i),\qquad
 \zeta_{k,i}=(\sigma_0\epsilon_k^{0,N}+v_{k,i}\epsilon_k^{i,N})^2
                   -(\sigma_0^2+v_{k,i}^2).
\]
Although $\zeta_{k,i}$ are dependent across firms through the common
innovation, they have conditional mean zero and uniformly bounded
conditional second moments. Thus $L_t^N=\delta\Sigma_t(c_{k,i}\zeta_{k,i})$
is a martingale, and Doob's and Jensen's inequalities give
\[
 \mathbb E\sup_{t\le T}|L_t^N|^2
 \le\frac{C\delta^2}{N}\sum_{k<K}\sum_i\mathbb E|y_{k,i}|^4
 \le C_T\delta
\]
by Lemma~\ref{le.scalingdefaultmomentbound}. Its predictable counterpart is
\begin{equation}
 \frac{\delta}{2}\Sigma_t\bigl(y_{k,i}^2
       \partial_{xx}\psi(y_{k,i},\alpha_i)(\sigma_0^2+v_{k,i}^2)\bigr)
 =\frac12\int_0^{\lfloor t/\delta\rfloor\delta}
   \left\langle\hat\Gamma_s^N,
    x^2\bigl(\sigma_0^2+\sigma_1^2(x,\hat\mu_s^{N})\bigr)
                        \partial_{xx}\psi\right\rangle\,ds.
 \label{eq.scalingdefault8}
\end{equation}
Extending the integral to $t$ costs $O(\delta)$ by the maximal
moment bound. Combining these estimates yields
\begin{equation}
 \mathbb E\sup_{t\le T}|\xi_t^\psi(\hat\Gamma^N,W^N,\hat J^N)|
       \le C_T(\sqrt\delta+N^{-1/2})\longrightarrow0.
 \label{eq.scalingdefault14}
\end{equation}

\textit{Passage to the limit.}
By Theorem~\ref{thm.scalingdefaulttight}, consider any subsequential limit
\begin{equation}
 (\hat\Gamma^N,W^N,\hat J^N)\Longrightarrow(\Gamma,W,J)
 \quad\text{in }D([0,T],\mathcal P_3(\mathsf E)\times\mathbb R^2).
 \label{eq.scalingdefault4}
\end{equation}
The initial convergence under Assumption~\ref{as.scalingdefaultinit},
proved in Section~\ref{sec.scalingproof}, gives $\Gamma_0=\mu_0\otimes G$.
Lemma~\ref{le.scalingdefaultsecmomentcont} gives joint Skorokhod convergence
of the integrands in $\xi^\psi$ together with the driving processes.
In the filtration $\mathbf F_t^N=\mathbb F^{\lfloor t/\delta\rfloor,N}$,
$W^N$ is a martingale and $\hat J^N$ is adapted and nondecreasing, with
\[
 \sup_N\mathbb E[[W^N]_T]\le T,\qquad
 \sup_N\mathbb E[\hat J_T^N]\le C_T,
\]
where the second bound follows from Lemma~\ref{le.scalingdefaultproborder}.
These estimates give uniform tightness of the semimartingale integrators
$(t,W^N,\hat J^N)$. Consequently,
\cite[Theorem~2.2]{kurtz1991weak}, after localization, yields
\begin{equation}
 \xi^\psi(\hat\Gamma^N,W^N,\hat J^N)
       \Longrightarrow\xi^\psi(\Gamma,W,J)
 \quad\text{in }D([0,T],\mathbb R).
 \label{eq.scalingdefault15}
\end{equation}
By~\eqref{eq.scalingdefault14}, the limiting residual vanishes
almost surely. Proposition~\ref{prop.scalingdefaultindepincrem}
identifies $W$ as Brownian in the joint limiting filtration, so this
is the claimed weak equation. Linearity extends it to finite sums
of tensor tests. Taking $h\equiv1$ gives~\eqref{eq.scalingdefaultlimit},
while $\varphi\equiv1$ shows that the mark marginal remains $G$;
no independence between values and marks at positive times is used.
\end{proof}